\documentclass[11pt,twoside]{amsart}

\calclayout
\allowdisplaybreaks
\usepackage[T1]{fontenc}
\usepackage{lmodern}
\usepackage[english]{babel}
\usepackage{amssymb,mathtools}
\usepackage[alphabetic,initials]{amsrefs}
\usepackage{microtype,comment}
\usepackage{enumitem}
\usepackage[dvipsnames]{xcolor}
\usepackage{todonotes}
\usepackage[
  hypertexnames=false,
  colorlinks=true,
  linkcolor=black,
  anchorcolor=black,
  citecolor=black,
  urlcolor=black,
  filecolor=black
]{hyperref}
\usepackage[capitalise]{cleveref}

\usepackage{cleveref}

\newtheorem{theorem}{Theorem}[section]
\newtheorem{lemma}[theorem]{Lemma}
\newtheorem{proposition}[theorem]{Proposition}
\newtheorem{corollary}[theorem]{Corollary}
\theoremstyle{definition}
\newtheorem{definition}[theorem]{Definition}
\newtheorem*{definition*}{Definition}
\newtheorem{example}[theorem]{Example}
\theoremstyle{remark}
\newtheorem{remark}[theorem]{Remark}
\newtheorem*{remark*}{Remark}
\numberwithin{equation}{section}

\AddToHook{env/lemma/begin}{\crefalias{theorem}{lemma}}
\AddToHook{env/proposition/begin}{\crefalias{theorem}{proposition}}
\AddToHook{env/corollary/begin}{\crefalias{theorem}{corollary}}
\AddToHook{env/definition/begin}{\crefalias{theorem}{definition}}
\AddToHook{env/example/begin}{\crefalias{theorem}{example}}
\AddToHook{env/remark/begin}{\crefalias{theorem}{remark}}

\theoremstyle{plain}
\newtheorem{introtheorem}{Theorem}

\crefname{introtheorem}{Theorem}{Theorems}

\newcommand{\one}{\mathbf{1}}
\newcommand{\Ver}[1]{\operatorname{Ver}_{#1}}
\newcommand{\Verp}{\Ver p}
\newcommand{\fa}{\mathfrak{a}}
\newcommand{\fb}{\mathfrak{b}}
\newcommand{\fj}{\mathfrak{j}}
\newcommand{\fm}{\mathfrak{m}}
\newcommand{\fs}{\mathfrak{s}}
\newcommand{\ff}{\mathfrak{f}}
\newcommand{\fn}{\mathfrak{n}}
\newcommand{\fq}{\mathfrak{q}}
\newcommand{\fso}{\mathfrak{so}}

\newcommand{\cA}{\mathcal{A}}
\renewcommand{\Vec}{\mathsf{Vec}}
\newcommand{\sVec}{\mathsf{sVec}}
\newcommand{\End}{\underline{\operatorname{End}}}
\DeclareMathOperator{\Ann}{Ann}

\newcommand{\fg}{\mathfrak{g}}
\newcommand{\fh}{\mathfrak{h}}
\newcommand{\ft}{\mathfrak{t}}
\newcommand{\fsl}{\mathfrak{sl}}
\newcommand{\fgl}{\mathfrak{gl}}
\newcommand{\cJ}{\mathcal{J}}
\DeclareMathOperator{\Hom}{Hom}
\DeclareMathOperator{\Aut}{Aut}
\DeclareMathOperator{\Der}{Der}
\DeclareMathOperator{\Lie}{Lie}
\DeclareMathOperator{\GL}{GL}
\DeclareMathOperator{\ad}{ad}
\DeclareMathOperator{\id}{id}
\DeclareMathOperator{\tr}{tr}
\DeclareMathOperator{\Tr}{Tr}
\DeclareMathOperator{\diag}{diag}

\newcommand{\tte}{\mathtt{e}}

\newcommand{\ttK}{\mathtt{K}}
\newcommand{\ttV}{\mathtt{V}}

\newcommand{\CE}{\mathrm{CE}}

\title[Strongly semisimple Lie algebras]{Strongly semisimple Lie algebras in $\Verp$}

\author{I. Angiono}
\address{Angiono: FaMAF-CIEM (CONICET), Universidad Nacional de C\'ordoba, Medina Allende s/n, Ciudad Universitaria, 5000 C\'ordoba, Argentina}
\email{ivan.angiono@unc.edu.ar}

\author{A. Czenky}\address{Czenky: Department of Mathematics, University of Southern California,
3620 S. Vermont Ave., Los Angeles, CA 90089, USA}
\email{czenky@usc.edu}

\author{P. Etingof}\address{Etingof: Department of Mathematics, Massachusetts Institute of Technology,
77 Massachusetts Avenue, Cambridge, MA 02139, USA}
\email{etingof@math.mit.edu}

\author{V. Ostrik}\address{Ostrik: Department of Mathematics, University of Oregon,
Eugene, OR 97403, USA}
\email{vostrik@uoregon.edu}

\author{J. Plavnik}\address{Plavnik: Department of Mathematics, Indiana University, Bloomington, IN 47405, USA, \& Department of Mathematics
and Data Science, Vrije Universiteit Brussel, Pleinlaan 2, 1050 Brussels, Belgium}
\email{jplavnik@iu.edu}

\author{G. Sanmarco}\address{Sanmarco: Iliad}
\email{sanmarcoguille@gmail.com}


\begin{document}
\begin{abstract}
We develop the structure theory of Lie algebras with non-degenerate Killing form in the Verlinde category $\Verp$, $p\geq5$, following the classical steps of Killing and Cartan. For such a Lie algebra $\fg$, we introduce split Cartan subalgebras
and show that they are precisely the centralizers of maximal tori
in the unit-isotypic component $\fg_{\mathrm{cl}}$, which is a
restricted Lie algebra.
Each split Cartan subalgebra is the direct sum of its toral center
and simple ideals with zero unit-isotypic component. It is a torus
exactly when $\fg$ is a Lie superalgebra.
We prove that the ordinary automorphism group scheme of $\fg$ is smooth, with reductive identity component and Lie algebra $\fg_{\mathrm{cl}}$, and that the split Cartan subalgebras are conjugate under this group and correspond to its maximal tori.
Such a torus grades $\fg$ by its character lattice, with each non-zero
root space simple over the corresponding Cartan subalgebra. This yields
a symmetrizable contragredient presentation of $\fg$ over a split
Cartan subalgebra, with simple roots forming a basis of the lattice.
Conversely, a finite-length contragredient Lie algebra has
non-degenerate Killing form exactly when the form restricts
non-degenerately to degree zero.
\end{abstract}
\maketitle

\section{Introduction}

The classification of complex semisimple Lie algebras by Killing and Cartan has strongly influenced modern algebra and representation theory. Essentially, it follows three steps: find a Cartan subalgebra, decompose the algebra into root spaces, and use the simple roots to extract a Cartan matrix, which determines the algebra \cite{H}. One is then left with the classification of Cartan matrices, where the Weyl group plays a fundamental role.

For Lie algebras over algebraically closed fields of characteristic $p>3$ and for Lie superalgebras over $\mathbb C$, the same steps work equally well when the Killing form is non-degenerate \cites{Sel,MS,BZ,Kac}, while those with degenerate Killing form often require exceptional methods.

In a complex semisimple Lie algebra, a Cartan subalgebra is simply a maximal torus, that is, a maximal abelian subalgebra of semisimple elements. It is its own centralizer, and there is nothing else to say about its structure. In positive characteristic, the Cartan subalgebras of a restricted Lie algebra are the centralizers of its maximal tori \cite{SF}*{Theorem 2.4.1}, and maximal tori need not be conjugate \cite{Dem}. However, when the Killing form is non-degenerate, the centralizer of a maximal torus is again the torus itself \cites{Sel,BZ}.
A similar story holds for Lie superalgebras over $\mathbb C$: a Cartan subalgebra is determined by a Cartan subalgebra $\ft$ of the even part \cites{Sch,PS}, but it can be larger than $\ft$. For the queer Lie superalgebra it has a non-zero odd part, it is not abelian, and only its even part is central. Such subalgebras are called \emph{quasitoral} \cite{GSS}. Their irreducible modules are Clifford modules, so root spaces are no longer lines, and a Kac--Moody theory over them was developed only recently \cites{SS,APS}.
None of this occurs when the Killing form is non-degenerate, where the Cartan subalgebra is again an even torus \cite{Kac}.

One can define a notion of Lie algebra in any symmetric tensor category $\mathcal C$, in any base field $\Bbbk$. 
Over the complex numbers, if $\mathcal{C}$ has moderate growth, the theorem of Deligne
gives a symmetric tensor functor $\mathcal{C}\to\sVec$ \cite{D}, which sends each Lie algebra in $\mathcal{C}$ to a Lie superalgebra.
However, over an algebraically closed field $\Bbbk$ of characteristic $p>0$ the story is substantially more involved. It turns out that no single finite category can play the role of $\sVec$ in Deligne's theorem, and instead one has to consider an infinite nested family \cites{BEO,Cou,CEO-incomp}
\[
\Vec\subset\sVec\subset\Verp\subset\Ver{p^2}\subset\cdots\subset\Ver{p^n}\subset\cdots,
\]
where all the inclusions are strict as long as $p\geq5$, which we assume throughout.
It was conjectured that every symmetric tensor category of moderate growth over $\Bbbk$ admits a symmetric tensor functor to the union of this family \cite{BEO}*{Conjecture 1.4}.
This was proved for fusion categories in \cite{O}, for Frobenius exact categories in \cite{CEO}, for finite categories in \cite{CF}, and a proof of the general case appeared only recently \cite{CEFNO}.

\medbreak
In this paper we initiate a systematic study of Lie algebras with non-degenerate Killing form in the Verlinde category $\Verp$.
In previous work \cite{ACEOPS} we coined the term \emph{strongly semisimple} for such Lie algebras, and proved that they are semisimple and that all their derivations are inner.

Following the classical steps, we first need a satisfactory notion of Cartan subalgebra.
For a Lie algebra $\fg$ in $\Verp$, we say that a subalgebra $\fh\subseteq\fg$ is a \emph{split Cartan subalgebra} if the adjoint action of $\fh_{\mathrm{cl}}$ induces a weight decomposition
\[
  \fg=\bigoplus_{\alpha\in\fh_{\mathrm{cl}}^*}\fg_\alpha,
  \qquad \fg_0=\fh,
\]
where $\fg_\alpha\subseteq\fg$ is the space where $\fh_{\mathrm{cl}}$ acts via $\alpha$, see Definition \ref{def:split-cartan}.

Our first results describe these in a more intrinsic way when $\fg$ is strongly semisimple.

\begin{introtheorem}[\Cref{thm:cartan-correspondence,thm:structure}]\label{thm:intro-cartan}
Let $\fg$ be a strongly semisimple Lie algebra in $\Verp$.
\begin{enumerate}[leftmargin=*,label=\rm{(\roman*)}]
\item The split Cartan subalgebras of $\fg$ are exactly the centralizers of the maximal tori of the classical part $\fg_{\mathrm{cl}}\in \Vec$.
More precisely, $\ft\mapsto C_\fg(\ft)$ and $\fh\mapsto\fh_{\mathrm{cl}}$ are mutually inverse bijections between the maximal tori of $\fg_{\mathrm{cl}}$ and the split Cartan subalgebras of $\fg$.
\item Every split Cartan subalgebra $\fh$ is an orthogonal direct sum of ideals
\[
 \fh=\ft\oplus\fs_1\oplus\cdots\oplus\fs_m,
\]
where $\ft=\fh_{\mathrm{cl}}$ is the center of $\fh$ and each $\fs_i$ is a simple Lie algebra without invariants on which the Killing form of $\fg$ is non-degenerate.
\end{enumerate}
\end{introtheorem}

For Lie superalgebras, the classical definition of Cartan subalgebra already presents subtleties in the sense that it can be non-abelian and strictly larger than its torus, with root spaces that are not lines, but this does not happen when the Killing form is non-degenerate.
In $\Verp$ it does occur, and in a richer form.
Already for $\fg=\fsl(L_1\oplus L_2)$, where $L_2$ is the simple object of dimension two, it is $\ft\oplus\fsl(L_2)$, and $\fsl(L_2)$ is a simple Lie algebra with a sophisticated representation theory \cite{V}.
In general, a split Cartan subalgebra is quasitoral, in the sense that its classical part is central, but it is nilpotent only when it equals $\ft$, which happens exactly when $\fg$ is a Lie superalgebra, see Proposition \ref{prop:anchored-factors}.
The ideals $\fs_i\subseteq \fh$ have no counterpart in  $\Vec$ nor $\sVec$. When $p=5$, we prove that each of them is isomorphic to $\fsl(L_2)$ in Proposition \ref{prop:ver5}. For general $p\geq7$ they might not be linearly reductive, but we show that they contain a canonical $\fsl(L_2)\hookrightarrow \fs_i$, see Proposition \ref{prop:anchored-factors}. We postpone a more careful study of their structure, and potential classification, to future work.

\smallskip
Classically, all Cartan subalgebras are conjugate under the group of inner automorphisms, and this is what makes the root system an invariant of the Lie algebra.
As recalled above, conjugacy can fail for restricted Lie algebras.
We prove conjugacy for strongly semisimple
Lie algebras in $\Verp$, via a (classical) reductive group. More precisely, let $A=\Aut_{\Verp}(\fg)$ be the affine group scheme over $\Bbbk$ of automorphisms of $\fg$.

\begin{introtheorem}[Th. \ref{thm:cartan-conjugacy}, Prop. \ref{prop:reductive}, Th. \ref{thm:integration}, Cor. \ref{cor:cartan-algebraic-tori}, Cor. \ref{cor:normalizers}]\label{thm:intro-group}
Let $\fg$ be a strongly semisimple Lie algebra in $\Verp$.
\begin{enumerate}[leftmargin=*,label=\rm{(\roman*)}]
\item The group scheme $A$ is smooth, its identity component $A^\circ$ is reductive, and $\ad\colon\fg_{\mathrm{cl}}\to\Lie A$ is an isomorphism of restricted Lie algebras.
\item For every split Cartan subalgebra $\fh$ of $\fg$ there is a unique torus $T\subseteq A$ with $\Lie T=\ad(\fh_{\mathrm{cl}})$.
It is a maximal torus of $A^\circ$, and $\fh\mapsto T$ is an $A^\circ(\Bbbk)$-equivariant bijection between the split Cartan subalgebras of $\fg$ and the maximal tori of $A^\circ$.
\item Any two split Cartan subalgebras of $\fg$ are conjugate under $A^\circ(\Bbbk)$, and the stabilizer of $\fh$ in $A^\circ(\Bbbk)$ is $N_{A^\circ}(T)(\Bbbk)$.
\end{enumerate}
\end{introtheorem}

Thus, the classical part of a strongly semisimple Lie algebra is the Lie algebra of a connected reductive group, which acts on $\fg$ by automorphisms.
By conjugacy, the dimension of $\ft$, the number $m$ of factors $\fs_i$ and their isomorphism classes do not depend on $\fh$. The quotient of the stabilizer of $\fh$ by $T(\Bbbk)$ is the Weyl group of the reductive group $A^\circ$; it thus acts on the characters of $T$ and permutes the root spaces.
For Lie superalgebras over $\mathbb C$ this role is played by the Weyl group of the even part \cite{CW}*{\S1.2}; in the quasireductive case it acts on the whole quasitoral Cartan subalgebra, not only on its torus \cite{GSS}*{\S7.1}.

The torus $T$ allows us to remove a difficulty of the second step in the Killing--Cartan classification, that is already present for restricted Lie algebras. Namely, the weights of the Lie algebra $\ft=\fh_{\mathrm{cl}}$ on $\fg$ lie in $\ft^*$, a vector space over a field of characteristic $p$, where there is no lattice and no notion of positivity.
Instead of the weights of $\ft$ we can now use the characters of $T$. 
Yet another difficulty concerns the length of the root spaces. Classically they are lines, and this remains true in characteristic $p$ and for Lie superalgebras when the Killing form is non-degenerate \cites{Sel,Kac}.
In $\Verp$ a root space is a module over $\fh$.
Its classical part is zero or a line, being a root space of the reductive group $A^\circ$, but this says nothing about the non-classical part. What replaces one-dimensionality is simplicity over $\fh$, as for the queer Lie superalgebra over its quasitoral Cartan subalgebra.

\begin{introtheorem}[Theorems \ref{thm:lattice} and \ref{thm:root-modules}]\label{thm:intro-roots}
Let $\fh$ be a split Cartan subalgebra of a strongly semisimple Lie algebra $\fg$ in $\Verp$, with $\ft=\fh_{\mathrm{cl}}$ and $T$ as in Theorem \ref{thm:intro-group}.
Let $Q$ be the character lattice of $T$, and let $\fg=\bigoplus_{\chi\in Q}\fg_\chi$ be the grading of $\fg$ given by the action of $T$.
\begin{enumerate}[leftmargin=*,label=\rm{(\roman*)}]
\item We have $\fg_0=\fh$. The characters $\chi$ with $\fg_\chi\neq0$ generate $Q$, and the rank of $Q$ is the dimension of $\ft$.
\item The torus $\ft$ acts on $\fg_\chi$ through the differential $d\chi\in\ft^*$.
The map $\chi\mapsto d\chi$ has kernel $pQ$, and $\fg_\chi=0$ for every non-zero $\chi\in pQ$.
\item The Killing form restricts to a perfect pairing between $\fg_\chi$ and $\fg_{-\chi}$, and $\fg_\chi$ is orthogonal to $\fg_\psi$ if $\chi+\psi\neq0$.
\item For every $\chi\neq0$, the $\fh$-module $\fg_\chi$ is zero or simple.
In particular, $\fg$ is a semisimple $\fh$-module.
\end{enumerate}
\end{introtheorem}

The last part of the theorem is one of the main technical results of the paper. The proof uses non-standard tools: contractions of Lie algebras \cites{Seg,IW} and bounds on the dimension of tori that act on a Lie algebra with a non-degenerate trace form.

\smallskip
The third step in the Cartan--Killing classification is to extract from this decomposition the data that determine $\fg$.
Classically, one chooses positive roots and simple root vectors; the Cartan matrix $A$ encodes how $\fh$ acts on them, and then reconstructs $\fg\cong \fg(A)$ using the Kac--Moody construction \cite{KacBook}.
Returning to our strongly semisimple algebra $\fg \in \Verp$ in the setting of Theorem \ref{thm:intro-roots}, a choice of positive characters in $Q$ gives a triangular decomposition
\[
 \fg=\fn^-\oplus\fh\oplus\fn^+.
\]
In place of the simple root spaces we take the \emph{primitive} subobjects
\[
 P^\pm=\fn^\pm\cap[\fn^\mp,\fn^\mp]^\perp,
\]
where $\perp$ refers to the Killing form. The definition identifies $P^-$ with $(\fn^+/[\fn^+,\fn^+])^*$.
The perfect pairing in Theorem \ref{thm:intro-recognition}\ref{item:intro-recognition-1} below identifies it with $(P^+)^*$. In place of the Cartan matrix we take a contragredient datum: a module $\rho\colon\fh\otimes\ttV\to\ttV$ over a Lie algebra $\fh$, together with a morphism of $\fh$-modules $\mathtt d\colon\ttV\otimes\ttV^*\to\fh$.
For a reduced datum over $\fh$ with enough modules, the contragredient Lie algebra $\fg(\rho,\mathtt d)$ is generated by $\ttV^*$, $\fh$ and $\ttV$ in degrees $-1$, $0$ and $1$, with $\mathtt d$ as the bracket between $\ttV$ and $\ttV^*$, and it has no non-zero graded ideal meeting $\fh$ trivially. One particularly rich source of such $\mathtt d$ is a non-degenerate
symmetric invariant form $\ttK$ on $\fh$. If $\rho$ also satisfies
\textup{(SD1)} of \cite{APS}*{Definition~4.42}, then $(\rho,\ttK)$
is called a symmetrizable datum.

\begin{introtheorem}[Theorems \ref{thm:primitive-pairing} and \ref{thm:recognition}, Corollary \ref{cor:simple-character-basis}]\label{thm:intro-recognition}
In the setting of Theorem \ref{thm:intro-roots}, fix a triangular decomposition as above.
\begin{enumerate}[leftmargin=*,label=\rm{(\roman*)}]
\item\label{item:intro-recognition-1} The subobjects $P^\pm$ generate the Lie algebras $\fn^\pm$, and the Killing form restricts to a perfect pairing between $P^+$ and $P^-$.
\item The characters of $T$ occurring in $P^+$ form a basis of the lattice $Q$, and every character occurring in $\fn^\pm$ is a combination of them with coefficients in $\pm\mathbb Z_{\geq0}$.
\item Let $\rho\colon\fh\otimes P^+\to P^+$ and $\mathtt d\colon P^+\otimes P^-\to\fh$ be the restrictions of the bracket.
Then $(\rho,K_\fg|_\fh)$ is a symmetrizable datum with associated reduced datum $(\rho,\mathtt d)$, and we have  an isomorphism of graded Lie algebras
\[
 \fg(\rho,\mathtt d)\xrightarrow{\ \sim\ }\fg.
\]
\end{enumerate}
\end{introtheorem}

In particular, every strongly semisimple Lie algebra in $\Verp$ is symmetrizable contragredient, and the representation and root system theory of \cite{ACEOPS} apply to it.

The remaining question is which contragredient data produce strongly semisimple algebras.
\begin{introtheorem}[Theorems \ref{thm:cartan-type-criterion} and \ref{thm:cartan-type-classification}]\label{thm:intro-data}
Let $(\rho,\mathtt d)$ be a reduced contragredient datum over a Lie algebra $\fh$ in $\Verp$ with enough modules, and assume that $\fg=\fg(\rho,\mathtt d)$ has finite length.
\begin{enumerate}[leftmargin=*,label=\rm{(\roman*)}]
\item The Lie algebra $\fg$ is strongly semisimple if and only if the restriction of $K_\fg$ to $\fh$ is non-degenerate.
\item If this holds and $\fh_{\mathrm{cl}}$ is central in $\fh$, then $\fh$ is a split Cartan subalgebra of $\fg$.
\end{enumerate}
Consequently, a Lie algebra in $\Verp$ is strongly semisimple if and only if it is isomorphic to 
the finite-length contragredient Lie algebra of a reduced datum over a base $\fh$ with enough
modules, with $K_{\fg}|_{\fh}$ non-degenerate and $\fh_{\mathrm{cl}}$ central in $\fh$.
\end{introtheorem}

Definition \ref{def:strongly-semisimple-datum} calls a symmetrizable datum satisfying these conditions \emph{strongly semisimple}.
Remark \ref{rem:ss-symmetrizable} explains how to recover such a datum from a reduced presentation satisfying the
same conditions. Thus every strongly semisimple Lie algebra in $\Verp$ arises from a strongly
semisimple datum. Classification up to isomorphism also requires determining when two
data give isomorphic Lie algebras. 
The open problem of determining the possible data has two
parts. The first has no classical counterpart: to determine intrinsically the invariantless simple Lie algebras $\fs_i$ that occur in a split Cartan subalgebra, which we know only for $p=5$.
The second is to determine, over a given base $\fh$, the symmetrizable data $(\rho, K)$ that produce strongly semisimple algebras.
Here the Weyl groupoid introduced in \cite{ACEOPS}*{\S7} should play a fundamental role.

Finally, we give examples illustrating the behavior of the invariantless simple Cartan factors. Such a factor need not be linearly reductive, even when its own Killing form is non-degenerate and its categorical dimension is non-zero. Its Killing form can also vanish.

\subsection*{Acknowledgments} 
This work was supported by the American Institute of Mathematics through its
SQuaREs program.  I. A. was partially supported by CONICET and Secyt (UNC). The work of P. E. was partially supported by the NSF grant DMS-2502467.
A.C. was partially supported by Simons Collaboration Grant No. 999367. J.P. was partially supported by US NSF Grant DMS2146392 and by Simons Foundation Award
SFI-MPS-GCS-00008528-08 as part of the Simons Collaboration on Global Categorical Symmetries.

Some parts of this work were produced with assistance from Astra 6 and 6.2. In particular, the proofs of Lemma \ref{lem:adjoint-cocycles}, Theorem \ref{thm:cartan-conjugacy}~\ref{it:cartan-conjugacy-smooth} and Theorem \ref{thm:recognition}, and the ideas behind Proposition \ref{prop:restricted-trace-tori} and \S \ref{sec:contractions}, \ref{subsec:torus-bounds} were suggested by agents. We also used Fable 5.2 to assist with proof reading and reference checking.

\section{Split Cartan subalgebras and maximal tori}
\label{sec:split-cartan-tori}

We define split Cartan subalgebras and prove that, when the
Killing form is non-degenerate, they are precisely the centralizers
of maximal restricted tori.

\subsection{Definition and basic properties}
\label{sec:definition}

Fix an algebraically closed field $\Bbbk$ of characteristic $p\geq5$. 
Unless otherwise specified, our Lie algebras and modules have finite length in
$\Verp$. Enveloping algebras, free Lie algebras and auxiliary contragredient algebras are taken
in $\operatorname{Ind}(\Verp)$. We write $\tr$ for the categorical trace and $\Tr$ for the ordinary trace. As in \cite{ACEOPS}*{\S 6.2}, write $\fg=\fg_{\mathrm{cl}}\oplus\fg_{\mathrm{nc}}$, where $\fg_{\mathrm{cl}}$ is a sum of copies of $\one$ and $\fg_{\mathrm{nc}}$ has no copy of $\one$; we identify $\fg_{\mathrm{cl}}$ with the ordinary Lie algebra $\Hom_{\Verp}(\one,\fg)$. Recall that an object $X$ is \emph{invariantless} if $\Hom_{\Verp}(\one,X)=0$.

A Lie algebra $\fg$ in $\Verp$ (in the sense of \cite{ACEOPS}*{Definition 2.1}) is \emph{strongly semisimple} if its Killing form $K_\fg$ is non-degenerate \cite{ACEOPS}*{Definitions 4.6 and 4.7}.

\smallbreak

Let $\fa$ be a Lie algebra in $\Verp$ and let $\rho\colon\fa\otimes M\to M$ be an $\fa$-module. 
Recall from \cite{ACEOPS}*{\S 2.2} that $M^\fa$ denotes the largest subobject of $M$ annihilated by $\fa$; equivalently, $M^\fa=\ker(M\to\fa^*\otimes M)$, the arrow being adjoint to the action. We call it the \emph{invariant subobject}.
For any Lie subalgebra $\fa'\subseteq\fa$, restriction of the action gives $M^\fa\subseteq M^{\fa'}$.

For a subalgebra $\fa\subseteq\fg$, the \emph{centralizer} $C_\fg(\fa)$ is the invariant subobject for its adjoint action on $\fg$; thus $C_\fg(\fa)=\fg^\fa$. The center is $Z(\fg)=C_\fg(\fg)$. These are subobjects in $\Verp$.

\begin{definition}\label{def:split-cartan}
A subalgebra $\fh\subseteq\fg$ is a \emph{split Cartan subalgebra} if the adjoint action of $\fh_{\mathrm{cl}}$ induces a weight decomposition
\[
  \fg=\bigoplus_{\alpha\in\fh_{\mathrm{cl}}^*}\fg_\alpha,
  \qquad \fg_0=\fh,
\qquad \qquad \text{ where }
  \fg_\alpha\coloneqq  
  \bigcap_{t\in\fh_{\mathrm{cl}}}  \ker\bigl(\ad(t)-\alpha(t)\id_{\fg}\bigr).
\]
Each intersection can be computed using a basis of
$\fh_{\mathrm{cl}}$, so it is a finite intersection.
\end{definition}

\begin{remark}
By definition, $\fg_0$ is the common kernel of the operators $\ad(t)$, $t\in\fh_{\mathrm{cl}}$. Hence
\[
  [\fh_{\mathrm{cl}},\fh]=0,
  \qquad \fh=C_{\fg}(\fh_{\mathrm{cl}}).
\]
In particular, $\fh_{\mathrm{cl}}$ is abelian.
\end{remark}

The decomposition in Definition \ref{def:split-cartan} means that the
endomorphisms $\ad(t)$, $t\in\fh_{\mathrm{cl}}$, are simultaneously
diagonalizable; i.e., the canonical map
$\bigoplus_\alpha\fg_\alpha\to\fg$ is an isomorphism.

The next proposition gives an equivalent characterization of split
Cartan subalgebras.

\begin{proposition}\label{prop:intrinsic}
Let $\fh\subseteq\fg$ be a subalgebra, and set $\ft=\fh_{\mathrm{cl}}$. The following are equivalent:
\begin{enumerate}
  \item $\fh$ is a split Cartan subalgebra;
  \item $[\ft,\fh]=0$, the action of $\ft$ on $\fg$ is simultaneously
  diagonalizable, and $(\fg/\fh)^\ft=0$.
\end{enumerate}
In this case, every $\fg_\alpha$ is an $\fh$-submodule and
\[
  [\fg_\alpha,\fg_\beta]\subseteq\fg_{\alpha+\beta},\qquad
  N_\fg(\fh)=\fh,\qquad C_\fg(\fh)=Z(\fh).
\]
\end{proposition}
\begin{proof}
Assume that $\fh$ is split Cartan. Then $[\ft,\fh]=0$, and the weight decomposition gives
\[
  \fg/\fh\cong\bigoplus_{\alpha\neq0}\fg_\alpha.
\]
Thus $(\fg/\fh)^\ft=0$, proving the second condition.

Conversely, $[\ft,\fh]=0$ implies $\fh\subseteq\fg_0$. Since the action of $\ft$ is simultaneously diagonalizable, we have $(\fg/\fh)^\ft\cong\fg_0/\fh$. Hence $\fg_0=\fh$, as desired.

Now assume that any of these two conditions apply. For the bracket formula, Jacobi gives, schematically for $x\in\fg_\alpha$, $y\in\fg_\beta$, and $t\in\ft$,
\[
  [t,[x,y]]=[[t,x],y]+[x,[t,y]]=(\alpha(t)+\beta(t))[x,y].
\]
In particular, $[\fh,\fg_\alpha]\subseteq\fg_\alpha$, so every $\fg_\alpha$ is an $\fh$-submodule.

We show that $\fh$ is self-normalizing. Recall from \cite{ACEOPS}*{\S3} that $N_\fg(\fh)$ is the kernel of the morphism $\fg\to(\fg/\fh)\otimes\fh^*$ adjoint to $\fg\otimes\fh\to\fg\to\fg/\fh$; schematically, it is the largest subobject whose bracket with $\fh$ lies in $\fh$.
 The adjoint action induces an $\fh$-module structure on $\fg/\fh$. Taking invariants and restricting the action to $\ft\subseteq\fh$ gives
\[
 N_\fg(\fh)/\fh=(\fg/\fh)^\fh \subseteq(\fg/\fh)^\ft=0.
\]
This proves $N_\fg(\fh)=\fh$. Finally, $C_\fg(\fh)\subseteq C_\fg(\ft)=\fh$, so $C_\fg(\fh)=Z(\fh)$.
\end{proof}

\begin{remark}
If $\fg_{\mathrm{cl}}=0$, then $\fg$ is a split Cartan subalgebra of itself. Indeed, the action of its classical part has only the zero weight, with $\fg_0=\fg$.
\end{remark}

\begin{remark}
Self-normalization of $\fh$ on its own is not sufficient for $\fh$ to be split Cartan. Indeed, let $\ff=\fsl(L_2)$, put $\fg=\ff\oplus\ff$, and let $\fh$ be the diagonal copy of $\ff$. Then $\fg/\fh$ is the adjoint $\ff$-module, so its invariants are $Z(\ff)=0$. Thus $N_\fg(\fh)=\fh$. However, $\fh_{\mathrm{cl}}=0$ implies $\fg_0=\fg\neq\fh$, and $\fh$ is not split Cartan. 
\end{remark}

\begin{remark}
Also with non-trivial classical part, self-normalization of $\fh$ is not enough. Let $\fa=\mathfrak{sl}_2(\Bbbk)$, and let $\ft\subseteq\fa$
be its diagonal torus. Take
$\fg=\fa\oplus\ff\oplus\ff$ and $\fh=\ft\oplus\Delta\ff$.
Since $N_\fa(\ft)=\ft$ and $(\ff\oplus\ff)/\Delta\ff$ is the adjoint $\ff$-module with invariants $Z(\ff)=0$, we have $N_\fg(\fh)=\fh$.
However, $\fh_{\mathrm{cl}}=\ft$ and
$\fg_0=C_\fg(\ft)=\ft\oplus\ff\oplus\ff\supsetneq\fh$,
so $\fh$ is not split Cartan.
\end{remark}

\begin{remark}
If $\fg\in \Vec$ is ordinary, then $\fh_{\mathrm{cl}}=\fh$. Thus $\fh$ is split Cartan precisely when it is abelian, its adjoint action on $\fg$ is simultaneously diagonalizable, and $C_\fg(\fh)=\fh$. Thus, our definition is more restrictive than the usual modular definition of a Cartan subalgebra as a nilpotent self-normalizing subalgebra.

In $\Verp$, requiring nilpotence would exclude split Cartans with non-zero invariantless simple factors. In particular, that would exclude any subalgebra containing $\fsl(L_2)$, which is simple and linearly reductive.
\end{remark}

\subsection{Existence and characterization}
\label{sec:tori}
From now on, unless stated otherwise, we assume that $\fg$ is strongly semisimple \cite{ACEOPS}*{Definition 4.7}, and we write $K_\fg$ for its Killing form.

To construct split Cartan subalgebras from maximal tori, we first
equip $\fg_{\mathrm{cl}}$ with a restricted structure.

\begin{lemma}\label{lem:restricted}
Let $\fg$ be a strongly semisimple Lie algebra in $\Verp$. Then the adjoint map $\ad\colon\fg_{\mathrm{cl}}\to\Der_{\Verp}(\fg)$
is an isomorphism of ordinary Lie algebras. Hence, $\fg_{\mathrm{cl}}$ has a unique restricted structure satisfying
\[
  \ad(x^{[p]})=(\ad x)^p, \qquad x \in \fg_{\mathrm{cl}}.
\]
\end{lemma}
\begin{proof}
By \cite{ACEOPS}*{Theorem 4.12}, the internal adjoint map $\fg\to\underline{\Der}(\fg)$ is an isomorphism. Taking classical parts gives the asserted isomorphism of ordinary Lie algebras. Transporting the restricted structure $D^{[p]}=D^p$ on ordinary derivations through $\ad$ gives the unique restricted structure on $\fg_{\mathrm{cl}}$ with the stated property.
\end{proof}

In what follows, $\fg_{\mathrm{cl}}$ carries this restricted structure whenever $K_{\fg}$ is non-degenerate. A \emph{torus} of $\fg_{\mathrm{cl}}$ means an abelian restricted subalgebra on which the $p$-map is bijective. 


\begin{lemma}\label{lem:maximal-centralizer}
Let $\fg$ be a strongly semisimple Lie algebra in $\Verp$, and let $\ft\subseteq\fg_{\mathrm{cl}}$ be a torus. Then $(K_{\fg})|_{C_{\fg}(\ft)}$ is non-degenerate. 

Furthermore, if $\ft\subseteq\fg_{\mathrm{cl}}$ is a maximal torus, then $(K_{\fg})|_{\ft}$ is also non-degenerate and
\[
  C_{\fg}(\ft)_{\mathrm{cl}}=\ft.
\]
\end{lemma}
\begin{proof}
First we show that $(K_{\fg})|_{C_\fg(\ft)}$ is non-degenerate.

Since $\Bbbk$ is algebraically closed, $\ft$ has a basis $t_1,\ldots,t_r$ with $t_i^{[p]}=t_i$. By Lemma \ref{lem:restricted},
\[
  (\ad t_i)^p=\ad(t_i^{[p]})=\ad t_i.
\]
Write $\fg=\bigoplus_{j=1}^{p-1}L_j\otimes M_j$. Each $\ad t_i$ acts on the multiplicity spaces $M_j$ by endomorphisms annihilated by $T^p-T$. This polynomial has distinct roots, so these endomorphisms are diagonalizable. They commute because $\ft$ is abelian so they  simultaneously diagonalize on each $M_j$. Therefore it gives a decomposition
\[
\fg=\bigoplus_{\alpha\in\ft^*}\fg_\alpha,
  \qquad \fg_0=C_{\fg}(\ft),
\]
where $\fg_\alpha$ is the common kernel of the operators
$\ad(t)-\alpha(t)\id_{\fg}$, $t\in\ft$.
We want to prove the orthogonality of the weight spaces. Let
$\alpha,\beta\in\ft^*$. Invariance of $K_{\fg}$ gives, schematically
on $x\otimes y\in\fg_\alpha\otimes\fg_\beta$,
\[
  0=K_{\fg}([t,x],y)+K_{\fg}(x,[t,y])
  =(\alpha(t)+\beta(t))K_{\fg}(x,y).
\]
If $\alpha+\beta\neq0$, then we can choose $t\in\ft$ with $(\alpha+\beta)(t)\neq0$, so $K_{\fg}(x,y)=0$. In particular, $\fg_0$ is orthogonal to $\bigoplus_{\alpha\neq0}\fg_\alpha$. Hence the non-degeneracy of $K_{\fg}$ implies that of $(K_{\fg})|_{\fg_0}$.

\smallskip
Now assume that $\ft$ is maximal. We claim that $(K_{\fg})|_\ft$ is non-degenerate.

In the decomposition $\fg=\bigoplus_jL_j\otimes M_j$ above, the adjoint action of $x\in\fg_{\mathrm{cl}}$ on $L_j\otimes M_j$ is $\id_{L_j}\otimes\rho_j(x)$, where $\rho_j$ is a restricted representation on $M_j$ by Lemma \ref{lem:restricted}. Since $\tr_{L_j}(\id_{L_j})=j$, multiplicativity of the categorical trace gives
\[
K_{\fg}(x,y)=\sum_{j=1}^{p-1}
 j\,\Tr_{M_j}\bigl(\rho_j(x)\rho_j(y)\bigr).
\]
Thus $(K_{\fg})|_{\fg_{\mathrm{cl}}}$ is the ordinary trace form of the restricted representation $W=\bigoplus_{j=1}^{p-1}M_j^{\oplus j}$.

Put $C=C_{\fg_{\mathrm{cl}}}(\ft)=(\fg_0)_{\mathrm{cl}}$. As the unit-isotypic component of $\fg_0$, it is orthogonal to the remaining isotypic components. Hence $K_{\fg}|_C$ is non-degenerate.

For $x\in C$, write its restricted Jordan decomposition
as $x=x_s+x_n$. Both parts belong to the restricted
subalgebra generated by $x$, so they centralize $\ft$.
The restricted subalgebra generated by $\ft$ and $x_s$
is a torus; maximality therefore gives $x_s\in\ft$.
On $W$, the action of $x_n$ is nilpotent and commutes with
that of every $t\in\ft$, so their product has trace zero.
Consequently,
\begin{equation}\label{eq:toral-pairing}
 K_{\fg}(t,x)=K_{\fg}(t,x_s),\qquad t\in\ft.
\end{equation}
If $t\in\ft$ is orthogonal to $\ft$, this equality makes
it orthogonal to $C$. Non-degeneracy of $K_{\fg}|_C$ then gives
$t=0$, proving that $K_{\fg}|_\ft$ is non-degenerate.

\smallskip
Finally we show that $C=\ft$.

Let $N=C\cap\ft^\perp$, with $\ft^\perp$ as in \cite{ACEOPS}*{Definition 4.2}. Since $\ft$ is an ideal of $C$, so is $N$. By  \eqref{eq:toral-pairing}, $C=\ft\oplus N$, and for each $x\in N$, $x_s=0$.
Thus every element of $N$ acts nilpotently on $W$. Applying Engel's theorem \cite{ACEOPS}*{Theorem 3.3} successively to quotients, we obtain a $C$-stable filtration of $W$ on whose successive quotients $N$ acts trivially. Indeed, the common $N$-annihilator is $C$-stable because $N$ is an ideal.
As the trace is additive,
we obtain $K_{\fg}(N,C)=0$. Hence $N=0$ and $C=\ft$.
\end{proof}

We finish this subsection with a characterization of split Cartan subalgebras.

\begin{theorem}\label{thm:cartan-correspondence}
Let $\fg$ be a Lie algebra in $\Verp$ with non-degenerate Killing form. Then the assignments
\[
  \ft\longmapsto C_{\fg}(\ft),
  \qquad \fh\longmapsto\fh_{\mathrm{cl}}
\]
are mutually inverse bijections between the maximal tori of $\fg_{\mathrm{cl}}$ and the split Cartan subalgebras of $\fg$.
In particular, split Cartan subalgebras exist.
For a torus $\ft\subseteq\fg_{\mathrm{cl}}$ and $\fh=C_{\fg}(\ft)$, the following are equivalent:
\begin{enumerate}[leftmargin=*,label=\rm{(\roman*)}]
  \item $\ft$ is maximal;
  \item $\fh$ is a split Cartan subalgebra and $\fh_{\mathrm{cl}}=\ft$.
\end{enumerate}
\end{theorem}
\begin{proof}
Let $\ft$ be a maximal torus, and put $\fh=C_{\fg}(\ft)$.
By Lemma \ref{lem:maximal-centralizer}, $\fh_{\mathrm{cl}}=\ft$. The $\ft$-weight decomposition of $\fg$ has zero component $\fh$, so $\fh$ is a split Cartan subalgebra by definition.

Conversely, let $\fh$ be a split Cartan subalgebra and put $\ft=\fh_{\mathrm{cl}}$. By definition, $\ft$ is abelian, acts semisimply on $\fg$, and satisfies
\[
  C_{\fg}(\ft)=\fh,
  \qquad C_{\fg_{\mathrm{cl}}}(\ft)=\ft.
\]
We show that $\ft$ is a restricted torus. For $x\in\ft$, the operator $(\ad x)^p=\ad(x^{[p]})$ commutes with every $\ad t$, $t\in\ft$. Injectivity of $\ad$ implies $x^{[p]}\in C_{\fg_{\mathrm{cl}}}(\ft)=\ft$. Thus $\ft$ is a restricted subalgebra. If $x^{[p]}=0$, then $(\ad x)^p=0$. As  $\ad x$ is semisimple, we have that $\ad x=0$, and hence $x=0$ by Lemma \ref{lem:restricted}. The $p$-map on the finite-dimensional abelian algebra $\ft$ is therefore injective and, since $\Bbbk$ is perfect, bijective. Thus $\ft$ is a torus. Any torus containing $\ft$ is contained in
$C_{\fg_{\mathrm{cl}}}(\ft)=\ft$, proving maximality.

The two assignments are mutually inverse, proving the stated equivalence.
Existence follows by choosing a torus of maximal dimension in
$\fg_{\mathrm{cl}}$.
\end{proof}

\begin{example}\label{ex:nonmaximal-torus}
The condition $\fh_{\mathrm{cl}}=\ft$ in
Theorem \ref{thm:cartan-correspondence} cannot be omitted. Let
$\fg=\fsl_3(\Bbbk)$, regarded as a Lie algebra in $\Verp$, and set
\[
  d=\diag(1,0,-1),\qquad \ft=\Bbbk d.
\]
Its Killing form $K_{\fg}(x,y)=6\Tr(xy)$ is non-degenerate for $p\geq5$. The canonical restricted operation (given by the usual matrix $p$-power) is $d^{[p]}=d$, so $\ft$ is a torus.
Since the diagonal entries of $d$ are distinct,
\[
  C_{\fg}(\ft) =\fh = \{\diag(a,b,c):a+b+c=0\}.
\]
The adjoint action of $\fh$ gives the usual weight decomposition
of $\fsl_3(\Bbbk)$, whose zero component is $\fh$. Thus $\fh$
is split Cartan. However, $\ft$ is properly contained in the
two-dimensional torus $\fh$, so it is not maximal. In this example,
$\fh_{\mathrm{cl}}=\fh\neq\ft$.
\end{example}

\section{The structure of split Cartan subalgebras}\label{sec:structure}

In this section, we show that a split Cartan subalgebra decomposes  into its central torus and invariantless simple ideals. In addition, we construct the canonical $\fsl(L_2)$-action on these factors. In characteristic five, this allows us to identify every simple factor with $\fsl(L_2)$, and to classify the split Cartan subalgebras.

\subsection{The orthogonal decomposition}

We first show that invariantless abelian ideals are orthogonal to the whole algebra for every trace form. 
To do so, we need a technical result.

Recall that if $J\in \Verp$ is invariantless, then $S(J)$ is finite and its augmentation ideal is nilpotent, as used in \cite{ACEOPS}*{Theorem 6.11}.

\begin{lemma}\label{lem:abelian-trace}
Let $\fa$ be a Lie algebra in $\Verp$, and let $\rho\colon\fa\to\End(M)$ be a representation. Write
\[
  b_M(x,y)=\tr_M\bigl(\rho(x)\rho(y)\bigr).
\]
If $\fj\subseteq\fa$ is an invariantless abelian subalgebra, then $b_M(\fj,\fj)=0$. If $\fj$ is also an ideal, then $b_M(\fj,\fa)=0$.
\end{lemma}

\begin{proof}
Since $\fj$ is abelian and invariantless, $U(\fj)=S(\fj)$ has nilpotent augmentation ideal $\fm$. The finite filtration $(\fm^rM)_{r\geq0}$ satisfies 
\[
 \rho(\fj\otimes\fm^rM)\subseteq\fm^{r+1}M.
\]
Thus the products $\rho(\fj)\rho(\fj)\subseteq\End(M)$ form a
nilpotent subobject. Their trace vanishes by
\cite{ACEOPS}*{Lemma 4.8}, giving $b_M(\fj,\fj)=0$.

If $\fj$ is an ideal, the identity
$[\rho(\fa),\rho(\fj)]\subseteq\rho(\fj)$ also shows that
$\fa$ preserves each $\fm^rM$. Hence
$\rho(\fj)\rho(\fa)\subseteq\End(M)$ strictly lowers the same
filtration, and the same lemma gives $b_M(\fj,\fa)=0$.
\end{proof}

\begin{proposition}\label{prop:invariantless-structure}
Let $\fa$ be an invariantless Lie algebra in $\Verp$. Assume that a representation $\rho\colon\fa\to\End(M)$ has non-degenerate trace form $b_M$. Then $\fa$ is semisimple: it is an orthogonal direct sum of simple ideals, and the restriction of $b_M$ to each summand is non-degenerate.

\end{proposition}
\begin{proof}
By Lemma \ref{lem:abelian-trace}, every abelian ideal of $\fa$ lies in
the radical of $b_M$, hence is zero. Thus
\cite{ACEOPS}*{Theorem 4.5} decomposes $\fa$ into a direct sum of nonabelian simple
ideals. Distinct summands commute and are perfect, so invariance
of $b_M$ makes them orthogonal. Non-degeneracy of $b_M$ then gives
non-degeneracy on each summand.
\end{proof}

Notice that Lemma \ref{lem:abelian-trace} extends \cite{ACEOPS}*{Lemma 4.9} from the Killing form to arbitrary trace forms, while last statement corresponds to Cartan's criterion \cite{ACEOPS}*{Theorem 4.10}.

We end this subsection with the decomposition of each split Cartan subalgebra.

\begin{theorem}\label{thm:structure}
Let $\fg$ be a Lie algebra in $\Verp$ with non-degenerate Killing form $K_{\fg}$, and let $\fh$ be a split Cartan subalgebra. Put $\ft=\fh_{\mathrm{cl}}$. Then $\ft$ is a maximal restricted torus of $\fg_{\mathrm{cl}}$, and there is an orthogonal direct sum of Lie algebras
\[
  \fh=\ft\oplus\fs_1\oplus\cdots\oplus\fs_m.
\]
Each $\fs_i$ is an invariantless simple ideal of $\fh$; thus $[\fh,\fh]=\fh_{\mathrm{nc}}$ is semisimple.
The restrictions of $K_{\fg}$ to $\fh$, $\ft$, and each $\fs_i$ are non-degenerate, and
\[
  Z(\fh)=C_\fg(\fh)=\ft,\qquad
  [\fh,\fh]=\fs_1\oplus\cdots\oplus\fs_m.
\]
The simple ideals $\fs_i$ of $\fh$ are uniquely determined up to permutation. 
\end{theorem}
\begin{proof}
First we obtain an orthogonal decomposition $\fh=\ft\oplus\fs$ with $\fs$ invariantless.
By Theorem \ref{thm:cartan-correspondence}, $\ft$ is a maximal restricted
torus and $\fh=C_\fg(\ft)$. Moreover, Lemma \ref{lem:maximal-centralizer} gives that both $K_{\fg}|_\fh$ and $K_{\fg}|_\ft$ are non-degenerate. Denote $\fs=\fh\cap\ft^\perp$. Since $\ft=\fh_{\mathrm{cl}}$, the subobject $\fs$ is invariantless. As $\ft$ is central and $K_{\fg}$ is invariant, we have that
$K_{\fg}([\fh,\fs],\ft)=0$, so $\fs$ is an ideal of $\fh$. Hence
$\fh=\ft\oplus\fs$ is an orthogonal direct sum of Lie algebras,
and $K_{\fg}|_\fs$ is non-degenerate.

Next we decompose $\fs$ into simple ideals. Notice that the restriction $K_{\fg}|_\fs$ is the trace form of the adjoint action $\rho$ of $\fs$ on $\fg$. In fact,
\[
  \tr_\fg\bigl(\rho(x)\rho(y)\bigr)=K_{\fg}(x,y),
  \qquad x,y\in\fs.
\]
By Proposition \ref{prop:invariantless-structure}, we obtain an orthogonal decomposition $\fs=\fs_1\oplus\cdots\oplus\fs_m$ into  simple ideals such that the restriction of $K_{\fg}$ to each $\fs_i$ is non-degenerate.

Finally we prove the assertions about the center, the derived algebra, and uniqueness. 
Since each $\fs_i$ is nonabelian simple, $Z(\fs_i)=0$ and $[\fs_i,\fs_i]=\fs_i$. Thus $Z(\fh)=\ft$ and $[\fh,\fh]=\fs$. Further, Proposition \ref{prop:intrinsic} gives $C_\fg(\fh)=Z(\fh)=\ft$. Finally, the $\fs_i$ are exactly the minimal non-zero ideals of $\fs$, so they are uniquely determined up to permutation.
\end{proof}

\begin{remark}\label{rem:intrinsic-killing}
Notice that the form on $\fs_i$ in Theorem \ref{thm:structure} is $K_{\fg}|_{\fs_i}(x,y)=\tr_\fg(\ad x\,\ad y)$. Its intrinsic
Killing form is instead
\[
  K_{\fs_i}(x,y)=\tr_{\fs_i}(\ad_{\fs_i}x\,\ad_{\fs_i}y).
\]
These traces are taken on different modules. Thus the theorem implies neither that $\fs_i$ is strongly semisimple  nor that it is linearly reductive \cite{ACEOPS}*{\S2.2}. For example, $K_\fh$ vanishes on $\ft$, whereas $K_{\fg}|_\ft$ is non-degenerate. 
\end{remark}

\subsection{The canonical action on the simple factors}\label{sec:anchored}

Set $\ff=\fsl(L_2)\cong L_3$. We use the canonical Lie action $D_X$ of $\ff$ on each object $X$, given by the fundamental group of $\Verp$. This action is natural and compatible with tensor products. It is zero on $L_i$ if and only if $i=1$ or $p-1$. A Lie algebra $\fa$ is \emph{anchored} if there is a Lie algebra morphism $\phi\colon\ff\to\fa$ such that $\ad \circ \, \phi=D_\fa$, in the terminology of \cite{N}*{\S 2.8}, $(\fa,\phi)$ is a \emph{based Lie algebra}.

\begin{remark}\label{rem:trace-ciclicity}
Let $M\in\Verp$, and write $E=\End(M)$, with composition $m\colon E\otimes E\to E$ and symmetry $c_{E,E}$. The categorical trace $\tr_M$ satisfies the usual cyclicity
\[
 \tr_M\circ m=\tr_M\circ m\circ c_{E,E}.
\]
In particular, if $D\colon M\to M$ is an endomorphism, then, schematically,
\[
 \tr_M\bigl(D[A,B]\bigr)=\tr_M\bigl([D,A]B\bigr).
\]
This is an identity of morphisms $E\otimes E\to\one$, where $A,B\in E$ denote the two inputs and $[-,-]=m-m\circ c_{E,E}$. We also need cyclicity with $D$ a variable input. Writing $q=m-m\circ c_{E,E}$ for the commutator, associativity and cyclicity give
\[
 \tr_M\circ m\circ(\id_E\otimes q)
 =\tr_M\circ m\circ(q\otimes\id_E)\colon E^{\otimes3}\longrightarrow\one .
\]
In Proposition~\ref{prop:anchored} we precompose this identity with $D_M\otimes\rho\otimes\rho$.

Consequently, for $M=\fg$ and an endomorphism $D$ of $\fg$, we get
\begin{equation}\label{eq:trace-cyclicity}
 \tr_{\fg}\bigl(D[\ad x,\ad y]\bigr) =\tr_{\fg}\bigl([D,\ad x]\ad y\bigr),
\end{equation}
where $\ad x,\ad y$ denote, schematically, two inner derivations
of $\fg$.
\end{remark}

\begin{proposition}\label{prop:anchored}
Let $\fa$ be a Lie algebra in $\Verp$ with $Z(\fa)=0$. Assume that a representation $\rho\colon\fa\to\End(M)$ has non-degenerate trace form $b$. Then there is a morphism $\phi\colon\ff\to\fa$ uniquely determined by
\begin{align}\label{eq:anchored}
b(\phi(f),x)=\tr_M\bigl(D_M(f)\rho(x)\bigr).
\end{align}
This is the only morphism $\phi \colon \ff\to\fa$ such that $\ad \circ \, \phi=D_\fa$. Further, $\phi$ is a Lie algebra map, hence $\fa$ is anchored. If $\fa$ is not in $\sVec\subseteq \Verp$, then $\phi$ is injective.
\end{proposition}

\begin{proof}
Since $b$ is non-degenerate, the morphism
\begin{align*}
&\ff\otimes\fa\longrightarrow\one, & f\otimes &x\longmapsto\tr_M\bigl(D_M(f)\rho(x)\bigr)
\end{align*}
induces a unique morphism $\phi\colon\ff\to\fa$ satisfying \eqref{eq:anchored}. As the canonical action of $\ff$ is natural, the action map $\fa\otimes M\to M$ is of $\ff$-modules. Hence,
\[
 [D_M(f),\rho(x)]=\rho(D_\fa(f)x).
\]
Using the invariance of $b$, \eqref{eq:anchored}, Remark \ref{rem:trace-ciclicity} and the previous formula, we get
\begin{align*}
 b([\phi(f),x],y)
 &=b(\phi(f),[x,y])\\
 &=\tr_M\bigl(D_M(f)[\rho(x),\rho(y)]\bigr)\\
 &=\tr_M\bigl([D_M(f),\rho(x)]\rho(y)\bigr)
 \\
&
=\tr_M\bigl(\rho(D_\fa(f)x) \rho(y)\bigr)
 =b(D_\fa(f)x,y).
\end{align*}
Non-degeneracy now implies $[\phi(f),x]=D_\fa(f)x$. In other words,
\begin{align*}
\ad\left( \phi(f)\right)=D_\fa(f).
\end{align*}

We show that $\phi$ is a Lie algebra morphism. Using the identity just proved and that $D_\fa$ is a Lie action, we get
\[
 \ad\bigl([\phi(f),\phi(f')]-\phi([f,f'])\bigr) = [D_\fa(f),D_\fa(f')]-D_\fa([f,f'])=0.
\]
Thus $[\phi(f),\phi(f')]-\phi([f,f'])\in Z(\fa)=0$, as desired. If another morphism has the same adjoint action, its difference from $\phi$ also has image in $Z(\fa)$, proving uniqueness.

Finally, if $\fa$ has a noninvertible simple summand, then $D_\fa\neq0$. Hence $\phi\neq0$. Its domain has simple underlying object $L_3$, so $\phi$ is injective.
\end{proof}

\begin{proposition}
\label{prop:anchored-factors}
Let $\fg$ be a Lie algebra with non-degenerate Killing form. Let $\fs=\oplus_{i=1}^m\fs_i$ be the decomposition in simple factors from Theorem \ref{thm:structure}.
\begin{enumerate}[leftmargin=*,label=\rm{(\roman*)}]
\item\label{item:anchored-factors-i} Every simple factor $\fs_i$ has no $L_{p-1}$ summand.
\item\label{item:anchored-factors-ii} There exists a unique embedding $\phi_i\colon \ff\hookrightarrow\fs_i$, whose adjoint action is the canonical action $D_{\fs_i}$. Consequently, $m\leq\dim_\Bbbk\Hom(L_3,\fh)$.
\item\label{item:anchored-factors-iii} The canonical action of $\fsl(L_2)$ on $\fg$ is induced by the diagonal map
\[
\phi=\sum_{i=1}^m\phi_i\colon\ff\longrightarrow \fs=\bigoplus_{i=1}^m\fs_i.
\]
Explicitly,
\begin{align}\label{eq:Dg-adjoint-action}
[-,-]_{\fs \otimes \fg}\circ(\phi\otimes\id_{\fg})=D_{\fg}
\colon\ff\otimes\fg\longrightarrow\fg.
\end{align}
\item\label{item:anchored-factors-iv} We have $\fh=\ft$ if and only if $\fg\in\sVec$.
\end{enumerate}
\end{proposition}
\begin{proof}
\ref{item:anchored-factors-i} Let $J$ be the $L_{p-1}$-isotypic part of $\fs_i$.
Since $J\otimes J$ is a sum of copies of $\one$ and $\fs_i$
is invariantless, $J$ is abelian. By Lemma \ref{lem:abelian-trace},
$K_{\fg}(J,J)=0$. As $J$ is also orthogonal to all other isotypic parts,
the non-degeneracy of $K_{\fg}|_{\fs_i}$ gives $J=0$.

\smallbreak
\noindent \ref{item:anchored-factors-ii} The existence of unique embeddings $\phi_i$ follows from Proposition \ref{prop:anchored} applied to $\fs_i$ acting on $\fg$ with trace form $K_{\fg}|_{\fs_i}$. Each $\fs_i$ contains the copy $\phi_i(\ff)\cong L_3$, and the $\fs_i$ are linearly independent summands of $\fh$, so $m\leq\dim_\Bbbk\Hom(L_3,\fh)$.

\smallbreak
\noindent \ref{item:anchored-factors-iii} As the factors $\fs_i$ commute, $\phi=\sum_i\phi_i$ induces the canonical action $D_\fs$.

Applying Proposition \ref{prop:anchored} to the adjoint module of $\fg$ gives $\psi\colon\ff\to\fg$ such that $\ad \circ \, \psi=D_\fg$. Now, if $\iota\colon\ft\hookrightarrow\fg$ is the canonical inclusion, then
\[
 [-,-]_{\fg}\circ(\psi\otimes\iota)
 =D_\fg\circ(\id_\ff\otimes\iota)
 =\iota\circ D_\ft=0.
\]
Here, the first equality uses the relation between  $\psi$ and $D_\fg$, the second is the naturality of the canonical $\fsl(L_2)$-action applied to $\iota$, and the last uses that this action is trivial on $\ft$, a sum of copies of $\one$.
Thus, the image of $\psi$ is contained in $C_\fg(\ft)=\fh=\ft \oplus\fs$, and then in $\fs$ because $\Hom(L_3,\ft)=0$.

The corestriction of $\psi$ to $\fs$ gives rise to $D_\fs$ by naturality, so it equals $\phi$ by Proposition \ref{prop:anchored}. That is, $\psi=j\circ\phi$, where $j\colon\fs\hookrightarrow\fg$ is the inclusion, which shows the identity \eqref{eq:Dg-adjoint-action}.

\smallbreak
\noindent \ref{item:anchored-factors-iv} 
Finally,  if $\fh=\ft$, then $\fs=0$, so $\psi=0$ and $D_\fg=0$. The only simple objects on which the canonical $\fsl(L_2)$-action vanishes are $\one$ and $L_{p-1}$, so $\fg\in\sVec$. Conversely, if $\fg\in\sVec$, no subobject of $\fh\subseteq\fg$ can contain $L_3$. Part~\ref{item:anchored-factors-ii} then gives $m=0$, so $\fh=\ft$.
\end{proof}

\subsection{Characteristic five}\label{sec:five}

In characteristic five, the canonical embedding determines each
simple factor completely.

\begin{proposition}
\label{prop:ver5}
If $p=5$, then every simple factor in Theorem \ref{thm:structure} is isomorphic to $\fsl(L_2)$. Thus
\[
  \fh\cong\ft\oplus\fsl(L_2)^{\oplus m}.
\]
Every finite $\fh$-module on which $\ft$ acts semisimply (in particular, $\fg|_\fh$) is $\fh$-semisimple. 
\end{proposition}
\begin{proof}
Fix a simple factor $\fs_i$.
Recall that $\fs_i$ is invariantless and 
has no copies of $L_4$ by 
Proposition \ref{prop:anchored-factors} \ref{item:anchored-factors-i}.
Since $\Ver5=\Ver5^+\boxtimes\sVec$ and $\ff\otimes L_4=L_2$,
we may write $\fs_i=\ff\otimes A$ with $A\in\sVec$.

Let $b:\ff\otimes \ff\to \ff$ be the bracket. Since
$\Hom(\ff\otimes \ff,\ff)=\Bbbk b$ and $b$ is antisymmetric, the bracket of $\fs_i$ is of the form 
$b\otimes m$ for a supercommutative product $m$ on $A$.
The canonical embedding $\ff\to\fs_i$ has the form $x\mapsto x\otimes e$
with $e\in A_{\bar0}$. Its adjoint action is $D_{\fs_i}$, so
$m(e,a)=a$, and thus $e$ is a unit.

We claim that $A$ is a simple commutative algebra over the algebraically
closed field $\Bbbk$: if so, then $A=\Bbbk$ and $\fs_i\cong\ff$.
To check associativity, let $F,G,H:\ff^{\otimes3}\to \ff$
be the three cyclic iterated brackets. 
Notice that $F\ne0$. 
Suppose that $F$, $G$, $H$ span a 
one-dimensional vector subspace of $\Hom(\ff^{\otimes 3},\ff)$. 
Then the permutation of the inputs act by the sign representation, so $F$ factors through
$\Lambda^3\ff\cong\one$. But we get a contradiction since $\Hom(\one,\ff)=0$. Hence $F$, $G$, $H$ satisfy only one linear
relation $F+G+H=0$. Comparing their coefficients in Jacobi for $\ff\otimes A$ gives,
for homogeneous $a,b,c\in A$,
\[
 (ab)c=(-1)^{|a|(|b|+|c|)}(bc)a=a(bc).
\]
Hence $A$ is a finite-dimensional unital supercommutative
associative algebra. Every graded ideal $I\subseteq A$ gives
an ideal $\ff\otimes I$ of $\fs_i$, so $A$ is graded simple since $\fs_i$ is simple.
The ideal $J$ generated by $A_{\bar1}$ is graded and nilpotent since $A$ is supercommutative and finite-dimensional, hence $J=0$. Thus $A_{\bar1}=0$, as desired.

Finally, $\ff$ is linearly reductive \cite{V}, so is $\ff^{\oplus m}$. Indeed, taking the invariant subobject under one factor is exact by semisimplicity, and the commuting factors act on that subobject. Iterating gives exactness of $(-)^{\ff^{\oplus m}}$. For every finite module $U$, the functor
\begin{align*}
M\longmapsto\Hom_{\Verp}\bigl(\one,(U^*\otimes M)^{\ff^{\oplus m}}\bigr)
 =\Hom_{\ff^{\oplus m}}(U,M)
\end{align*}
is therefore exact. The $\ft$-weight spaces
of any $\fh$-module with semisimple $\ft$-action are
$\ff^{\oplus m}$-submodules since $[\ft,\fs]=0$, hence semisimple. This applies
to $\fg|_\fh$ by the defining weight decomposition.
\end{proof}

\section{Smoothness, conjugacy, and integration}\label{sec:smoothness}

Let $\fg$ be a Lie algebra in $\Verp$, and let $\cA=\underline{\Aut}(\fg)$ be its internal automorphism group scheme. For a commutative algebra $R$ in $\operatorname{Ind}(\Verp)$, the $R$-points of $\cA$ are the $R$-linear Lie algebra automorphisms of $R\otimes\fg$.

To obtain an ordinary group scheme, we follow \cite{V}*{\S 2.4}. Let $I\subseteq\mathcal O(\cA)$ be the ideal generated by the non-unit isotypic components. It is a Hopf ideal, and the quotient $\mathcal O(\cA)/I$ is an ordinary commutative Hopf algebra. The underlying ordinary group scheme of $\cA$ is
\[
A=\Aut_{\Verp}(\fg)=\operatorname{Spec}\bigl(\mathcal O(\cA)/I\bigr).
\]
All group schemes from now on are ordinary and affine. For such a group $H$, we write $H^\circ$ for its identity component and $\Lie H$ for its tangent Lie algebra at the identity. An action of $H$ on an object $Y=\bigoplus_i L_i\otimes V_i\in\Verp$ is a rational $H$-action on each space $V_i$.

In this section we study $A$, assuming that the Killing form of $\fg$ is non-degenerate. We first show that $\Lie A\cong\fg_{\mathrm{cl}}$, that $A$ is smooth, and that split Cartan subalgebras are conjugate under $A^\circ(\Bbbk)$. We then prove that $A^\circ$ is reductive,
and that split Cartan subalgebras correspond bijectively to maximal tori of $A^\circ$. This makes the structure theory of reductive groups available in the following sections.

\begin{remark}\label{rem:ce-differential}
We use the internal Chevalley--Eilenberg complex with adjoint coefficients and the differential from \cite{EH}*{\S 1}. Applying $\Hom_{\Verp}(\one,-)$ gives the ordinary cochain spaces
\[
 C^n=\Hom_{\Verp}\bigl(\one,\underline{\Hom}(\wedge^n\fg,\fg)\bigr) = \Hom_{\Verp}(\wedge^n\fg,\fg).
\]
We denote the induced differential by $d$. In this work we only use the part
\[
 C^1 \overset{d}{\longrightarrow} C^2 \overset{d}{\longrightarrow} C^3.
\]
Since only degrees $n\leq3<p$ occur, ordinary and dual exterior powers are canonically isomorphic in the degrees used here, without assuming $\fg\in\Verp^{+}$ as done in \cite{EH}*{\S 2.2}.
\end{remark}

Recall that $\fg$ is strongly semisimple. With this assumption, we next prove a vanishing result analogous to \cite{EH}*{Theorem 1.1(ii)}, which applies to linear reductive Lie algebras.

\begin{remark}\label{rem:casimir}
Let $\widetilde{K}_{\fg}=(K_{\fg}\otimes \id)(\id\otimes\operatorname{coev}):\fg\to\fg^*$ be the isomorphism induced by $K_{\fg}$,
$c_{\fg}=(\id\otimes\widetilde{K}_{\fg}^{-1})\operatorname{coev}\colon\one\to\fg\otimes\fg$. Then the adjoint Casimir is $\Omega=\id_{\fg}$.

\smallbreak

Indeed, $\Omega$ is the morphism
\[
 \Omega=[-,-]\circ(\id_\fg\otimes[-,-])
 \circ(c_{\fg}\otimes\id_\fg)\colon\fg\to\fg.
\]
Invariance of $K_{\fg}$ and cyclicity \eqref{eq:trace-cyclicity} give
\[
 K_{\fg}\circ(\Omega\otimes\id_\fg) 
 = \tr_\fg\circ m\circ(\ad\otimes\ad)=K_{\fg},
\]
where $m$ is composition in $\End(\fg)$. Hence $\Omega=\id_\fg$ since $K_{\fg}$ is non-degenerate.
\end{remark}

\begin{lemma}\label{lem:adjoint-cocycles}
The internal cohomology object $H^2_{\CE}(\fg,\fg)$ vanishes. In particular, for the ordinary cochain spaces of Remark~\ref{rem:ce-differential} we have
\[
  \ker(d\colon C^2\to C^3)=\operatorname{im}(d\colon C^1\to C^2).
\]
\end{lemma}
\begin{proof}
We will contract cochains using $c_{\fg}$. For $n=2,3$, we define
$\sigma_n\colon C^n\to C^{n-1}$ by
\[
 \sigma_n f=[-,-]\circ(\id_\fg\otimes f)
 \circ(\id_\fg\otimes\wedge)
 \circ(c_{\fg}\otimes\id_{\wedge^{n-1}\fg}),
\]
where $\wedge\colon\fg\otimes\wedge^{n-1}\fg\to\wedge^n\fg$ denotes the exterior multiplication. Thus $\sigma_n f$ is a morphism
$\wedge^{n-1}\fg\to\fg$.
We claim that the differential in Remark \ref{rem:ce-differential} satisfies
\begin{equation}\label{eq:casimir-homotopy}
 d\sigma_2f+\sigma_3df=\Omega\circ f=f,\qquad f\in C^2.
\end{equation}
We consider the action $a\colon\fg\otimes(\fg\otimes\fg)\to\fg\otimes\fg$ obtained by tensoring the adjoint action with itself. Since both $\widetilde{K}_{\fg}$ and the coevaluation are $\fg$-equivariant, so is  $c_{\fg}\colon 1 \to \fg \otimes \fg$. Hence,
\[
a\circ(\id_\fg\otimes c_{\fg})=0.
\]
Put $\widetilde f=f\circ\wedge\colon\fg\otimes\fg\to\fg$.
The morphism
\[
 R_f=[-,-]\circ(\id_\fg\otimes\widetilde f)
 \circ\bigl((a\circ(\id_\fg\otimes c_{\fg}))\otimes\id_\fg\bigr)
 \colon\fg\otimes\fg\to\fg
\]
therefore vanishes. Expanding the differential and using Jacobi gives
\[
 (d\sigma_2f+\sigma_3df-\Omega\circ f)\circ\wedge
 =R_f-R_f\circ c_{\fg,\fg}=0,
\]
where $c_{\fg,\fg}$ is the symmetry. Since $\wedge\colon\fg\otimes\fg\to\wedge^2\fg$ is an epimorphism, this proves \eqref{eq:casimir-homotopy}.

Thus $df=0$ implies $f=d(\sigma_2f)$. The reverse inclusion follows from $d^2=0$. To obtain the internal assertion, let $X$ be any simple object and replace $f$ by a morphism $X\otimes\wedge^2\fg\to\fg$. Give $X$ the trivial $\fg$-action. In the formula for $\sigma_n$, carry the $X$-input to $f$ using the symmetry. The calculation of \eqref{eq:casimir-homotopy} is then the same identity of morphisms with this extra input: the terms involving the action on $c_{\fg}$ vanish, and the remaining term is $\Omega\circ f=f$. Thus every family of cocycles parametrized by $X$ is a coboundary. Exactness of $\Hom_{\Verp}(X,-)$ and semisimplicity of $\Verp$ give the assertion.
\end{proof}

Note that Lemma \ref{lem:adjoint-cocycles} says that every infinitesimal deformation of the bracket of $\fg$ is induced by a change of basis.
We use this to prove smoothness of $A$ by comparing the dimension of the orbit of the bracket with the space of infinitesimal deformations. Conjugacy of split Cartan subalgebras then will follow from conjugacy of maximal tori in $\Lie A^\circ$.

\begin{theorem}\label{thm:cartan-conjugacy}
Let $\fg\in\Verp$ be a strongly semisimple Lie algebra.
\begin{enumerate}[leftmargin=*,label=\rm{(\roman*)}]
 \item\label{it:cartan-conjugacy-lie} The map $\ad\colon\fg_{\mathrm{cl}}\to\Lie A$ is an isomorphism of restricted Lie algebras.
 \item\label{it:cartan-conjugacy-smooth} The group scheme $A=\Aut_{\Verp}(\fg)$ is smooth.
 \item\label{it:cartan-conjugacy-conjugate} Any two split Cartan subalgebras of $\fg$ are conjugate under $A^\circ(\Bbbk)$.
\end{enumerate}
\end{theorem}
\begin{proof}
\ref{it:cartan-conjugacy-lie} For every ordinary commutative $\Bbbk$-algebra $R$, algebra maps $\mathcal O(\cA)\to R$ vanish on the non-unit isotypic components and hence factor through $\mathcal O(\cA)/I$. Thus $A(R)$ is naturally identified with $\cA(R)$, the group of $R$-linear Lie algebra automorphisms of $R\otimes\fg$.

We apply this to $R=\Bbbk[\varepsilon]/(\varepsilon^2)$. Then $\Lie A=\ker\bigl(A(R)\to A(\Bbbk)\bigr)$ consists of the $R$-linear Lie algebra automorphisms reducing to the identity modulo $\varepsilon$. Every $R$-automorphism with this reduction has the form $\id+\varepsilon D$, with $D\in C^1$, and preserves the bracket precisely when
\[
 D\circ[-,-]=[-,-]\circ(D\otimes\id_\fg+\id_\fg\otimes D).
\]
Thus $\Lie A=\Der_{\Verp}(\fg)$, with restricted structure
$D^{[p]}=D^p$. Now apply Lemma \ref{lem:restricted}.

\smallskip
\noindent\ref{it:cartan-conjugacy-smooth} Write $\fg=\bigoplus_{i=1}^{p-1}L_i\otimes V_i$, where $V_i\in\Vec_\Bbbk$ are the multiplicity spaces. The ordinary group scheme of automorphisms of the underlying object is $P=\prod_i\GL(V_i)$; see \cite{V}*{Corollary 3.4 and Proposition 3.10}. The group scheme $A$ is the closed stabilizer of $[-,-]$ in $P$, because the set of elements of $P(R)$ preserving $[-,-]_R$ is precisely $A(R)$. 

Let $P$ act on $C^2$ by transport of structure: for an ordinary commutative $\Bbbk$-algebra $R$,
\begin{align*}
 u\cdot\nu&=u\circ\nu\circ(u^{-1}\otimes u^{-1}), &  &u\in P(R),\quad \nu\in R\otimes_\Bbbk C^2.
\end{align*}
Let $\cJ$ be the $P$-stable affine scheme of antisymmetric operations on $\fg$ satisfying Jacobi, viewed as a closed subscheme of $C^2$.
Linearizing Jacobi at $[-,-]$ gives the differential $d\colon C^2\to C^3$ of Remark \ref{rem:ce-differential}: the operation $[-,-]+\varepsilon f$ satisfies Jacobi modulo $\varepsilon^2$ if and only if $df=0$. Hence the Zariski tangent space to $\cJ$ at $[-,-]$ is
\[
 T_{[-,-]}\cJ=\{f\in C^2:df=0\}=\ker(d\colon C^2\to C^3).
\]

Let $\theta\colon P\to\cJ$ be the orbit map at $[-,-]$. For $q\in C^1=\Lie P$, we have
\[
 \theta(\id+\varepsilon q)=[-,-]-\varepsilon\,dq,
\]
so $(d\theta)_e=-d$ and its kernel is $\Lie A$. Since $P$ is smooth,
Lemma \ref{lem:adjoint-cocycles} gives
\[
 \dim T_{[-,-]}\cJ
 =\dim\operatorname{im}(d\theta)_e=\dim P-\dim\Lie A.
\]

By \cite{M}*{Propositions 7.17 and 5.23}, the orbit
$O=P\cdot[-,-]$ is a locally closed subscheme of $\mathcal J$, isomorphic to $P/A$, and
\[
 \dim O=\dim P-\dim A.
\]
Since $P$ is irreducible, so is $O$, and $\dim_{[-,-]}O=\dim O$. Therefore
\[
 \dim P-\dim A
 \leq\dim_{[-,-]}\cJ
 \leq\dim T_{[-,-]}\cJ
 =\dim P-\dim\Lie A.
\]
Thus $\dim\Lie A\leq\dim A$. The reverse inequality always
holds, and equality is equivalent to smoothness by
\cite{M}*{Proposition 1.37}.

\smallskip
\noindent\ref{it:cartan-conjugacy-conjugate} The group $A^\circ$ is now smooth and connected, hence maximal restricted tori of $\Lie A^\circ$ are conjugate under $A^\circ(\Bbbk)$, see \cite{F}*{Chapter IV, \S 2}. Since the isomorphism $\ad\colon\fg_{\mathrm{cl}}\to\Lie A^\circ$ is $A^\circ$-equivariant, the same holds for maximal tori of $\fg_{\mathrm{cl}}$.
Given split Cartan subalgebras $\fh_1,\fh_2$, put
$\ft_i=(\fh_i)_{\mathrm{cl}}$. By Theorem \ref{thm:cartan-correspondence}, each $\ft_i$ is a maximal torus and $\fh_i=C_\fg(\ft_i)$. Choose $a\in A^\circ(\Bbbk)$ with $a(\ft_1)=\ft_2$. Then
\[
 a(\fh_1)=a\bigl(C_\fg(\ft_1)\bigr) =C_\fg\bigl(a(\ft_1)\bigr)=\fh_2,
\]
as desired.
\end{proof}

\begin{proposition}\label{prop:reductive}
The group $A^\circ$ is reductive.
\end{proposition}
\begin{proof}
By Theorem \ref{thm:cartan-conjugacy}, $A^\circ$ is smooth. Let $U$ be its unipotent radical, i.e. its largest smooth connected normal unipotent subgroup. To prove reductivity, we show that $U=1$. 

Using the isomorphism $\ad\colon\fg_{\mathrm{cl}}\to\Lie A$, we can identify $\Lie U$ with an ideal $N\subseteq\fg_{\mathrm{cl}}$.
The restriction $K_{\fg}|_{\fg_{\mathrm{cl}}}$ is non-degenerate, since the unit-isotypic component is orthogonal to all the other isotypic components. We will show that $K_{\fg}(N,\fg_{\mathrm{cl}})=0$, which implies $N=0$.

Write $\fg=\bigoplus_iL_i\otimes V_i$. Differentiating the $A^\circ$-action on each $V_i$ and using $\ad$ gives an action $\rho_i\colon \fg_{\mathrm{cl}} \to \fgl(V_i)$. Choose a filtration of $V_i$ by $A^\circ$-submodules with simple successive quotients. Since $U$ is normal and unipotent, it acts trivially on these quotients by \cite{M}*{Lemma 19.16}. Thus $\fg_{\mathrm{cl}}$ preserves the filtration and $N$ acts trivially on the quotients.

If $x\in N$ and $y\in\fg_{\mathrm{cl}}$, then $\rho_i(y)$ preserves each term of the filtration, while $\rho_i(x)$ sends it into the preceding term. Hence $\rho_i(x)\rho_i(y)$ has zero diagonal blocks in a basis adapted to the filtration, so its ordinary trace is zero. On $L_i\otimes V_i$,  $\ad x$ is $\id_{L_i}\otimes\rho_i(x)$. Thus
\[
K_{\fg}(x,y)
 =\sum_{i=1}^{p-1}\tr_{L_i}(\id_{L_i})\,
   \Tr_{V_i}\bigl(\rho_i(x)\rho_i(y)\bigr)
 =\sum_{i=1}^{p-1}i\,\Tr_{V_i}\bigl(\rho_i(x)\rho_i(y)\bigr)=0.
\]
Therefore $N=0$, so $\Lie U=0$. Since $U$ is smooth, $\dim U=\dim\Lie U=0$. Since it is also connected, $U=1$, as desired.
\end{proof}

We review some classical notions and fix notation. 
An \emph{algebraic torus} $T$ is an algebraic group isomorphic over $\Bbbk$ to $\mathbb G_m^r$ for some $r$. Its
\emph{character lattice} is
\[
 X^*(T)=\operatorname{Hom}_{\mathrm{alg.grp}}(T,\mathbb G_m).
\]
We write characters additively. Choosing an isomorphism $T\cong\mathbb G_m^r$ identifies the group $X^*(T)$ with $\mathbb Z^r$, where the tuple $(n_1,\ldots,n_r)$ corresponds to $(z_1,\ldots,z_r)\mapsto\prod_jz_j^{n_j}$.
For a finitely generated abelian group $\Lambda$, we denote by $D(\Lambda)$ the diagonalizable group scheme with character group $\Lambda$, defined on a commutative $\Bbbk$-algebra $R$ by
\[
 D(\Lambda)(R)=\operatorname{Hom}_{\mathrm{groups}}(\Lambda,R^\times).
\]
Thus $D(\mathbb Z^r)=\mathbb G_m^r$ and $D((\mathbb Z/p\mathbb Z)^r)=\mu_p^r$, where $\mu_p(R)=\{r\in R^\times\colon r^p=1\}$.

\smallskip
Let an affine group scheme $H$ act on an object $Y=\bigoplus_iL_i\otimes V_i\in\Verp$. If $\delta_i\colon V_i\to V_i\otimes\mathcal O(H)$ is the corresponding coaction, we define the \emph{fixed subobject} by
\begin{align*}
 Y^H&=\bigoplus_iL_i\otimes V_i^H,  & V_i^H&=\{v\in V_i:\delta_i(v)=v\otimes1\}.
\end{align*}
Finally, if $S\subseteq H$ is a subgroup scheme, $C_H(S)$ and $N_H(S)$ denote its centralizer and normalizer as group schemes.

\smallskip

Next we show that the classical part of a split Cartan subalgebra, a torus of derivations of $\fg$, integrates uniquely to an algebraic torus of automorphisms of $\fg$, which is maximal.

\begin{theorem}\label{thm:integration}
Let $\fh\subseteq \fg$ be a split Cartan subalgebra, and put $\ft=\fh_{\mathrm{cl}}$.
There is a unique algebraic torus $T\subseteq A$ with $\Lie T=\ad\ft$. It is a maximal torus of $A^\circ$.
\end{theorem}
\begin{proof}
Let $A_1\subseteq A$ denote the first Frobenius kernel. Since $A$ is an affine algebraic group, by \cite{M}*{Proposition 11.37} the assignment $S\mapsto\Lie S$ gives a bijection between closed subgroup schemes $S\subseteq A_1$ and restricted Lie subalgebras of $\Lie A$. Such $S$ are finite, and their rational representations correspond to restricted representations of $\Lie S$.

\smallskip
First we construct a diagonalizable subgroup $S\subseteq A$ with Lie algebra $\ad\ft$. By Theorem \ref{thm:cartan-conjugacy} \ref{it:cartan-conjugacy-lie}, $\ad\ft$ is a restricted Lie subalgebra of $\Lie A$. Hence there is a unique closed subgroup scheme $S\subseteq A_1$ with $\Lie S=\ad\ft$.

To see that $S$ is diagonalizable, choose a $\Bbbk$-basis $t_1,\ldots,t_r$ of $\ft$ with $t_i^{[p]}=t_i$, as in \cite{SF}*{Theorem 3.6(1)}. In any restricted representation of $\ft$, these elements act by commuting operators $D$ that satisfy $D^p-D=0$, hence diagonalizable. Thus the representation is a direct sum of one-dimensional submodules. The same holds for rational representations of $S$ by the correspondence above.
Thus $S$ is diagonalizable by \cite{M}*{Theorem 12.12}.

\smallskip
Next we obtain the required torus from the centralizer of $S$. To do so, let $H=C_A(S)$. By Theorem \ref{thm:cartan-conjugacy} \ref{it:cartan-conjugacy-smooth}, $A$ is smooth. As $S$ is diagonalizable, from \cite{Con}*{Lemma 2.2.4} we obtain that $H$ is smooth and $\Lie H=(\Lie A)^S$. The Frobenius correspondence for representations identifies $S$-fixed vectors with vectors annihilated by $\Lie S=\ad\ft$, see \cite{M}*{Propositions 11.35 and 11.37}. Using the Lie algebra isomorphism $\ad$ of Theorem \ref{thm:cartan-conjugacy} \ref{it:cartan-conjugacy-lie}, given $x\in\fg_{\mathrm{cl}}$, we see that $\ad x$ is annihilated by $\ad\ft$ exactly when $x$ centralizes $\ft$. Thus
\[
 \Lie H=(\Lie A)^S = \ad C_{\fg_{\mathrm{cl}}}(\ft)=\ad\ft,
\]
where the last equality follows from $C_\fg(\ft)=\fh$ and $\fh_{\mathrm{cl}}=\ft$.

We now show that $T=H^\circ$ is a torus. It is a smooth connected algebraic group, since $H$ is smooth. Since $\Lie T=\Lie H=\ad\ft$ contains no non-zero restricted-nilpotent elements, $T$ contains no subgroup isomorphic to $\mathbb G_a$, whose Lie algebra is non-zero and has zero $p$-operation. By \cite{M}*{Corollary 14.55}, every nontrivial connected unipotent subgroup variety of $T$ would contain such a subgroup. Hence $T$ has no nontrivial connected unipotent subgroup varieties, and it is a torus by \cite{M}*{Corollary 17.25}.
Notice that $T$ is maximal in $A^\circ$: a torus properly containing $T$ would have a Lie algebra properly containing $\ad\ft$, but this contradicts the maximality of $\ft$ as a restricted torus proved in Theorem \ref{thm:cartan-correspondence}.

\smallskip
Finally we prove the uniqueness. Let $T'\subseteq A$ be a torus with $\Lie T'=\ad\ft$, and let $T'_1=T'\cap A_1$ be its first Frobenius kernel. Since the Frobenius morphism has zero differential, we have $\Lie T'_1=\Lie T'=\ad\ft=\Lie S$. Thus $T'_1$ and $S$ are subgroup schemes of $A_1$ with the same restricted Lie algebra, and then \cite{M}*{Proposition 11.37} gives $T'_1=S$.

As $T'$ is commutative, it centralizes $T'_1=S$, so $T'\subseteq C_A(S)=H$. Since $T'$ is connected, we have that $T'\subseteq H^\circ=T$. Tori are smooth, so 
\[
\dim T'=\dim\Lie T'=\dim\ad\ft=\dim\ft=\dim T,
\]
where we use that $\ad$ is injective on $\fg_{\mathrm{cl}}$ by Theorem~\ref{thm:cartan-conjugacy} \ref{it:cartan-conjugacy-lie}. Hence $T'$ is a closed subgroup of the irreducible group $T$ of the same dimension, and
therefore $T'=T$.
\end{proof}

We finish this section with two consequences of the uniqueness of the torus assigned to each split Cartan subalgebra.

\begin{corollary}\label{cor:cartan-algebraic-tori}
The assignment $\fh\mapsto T$ of Theorem \ref{thm:integration} is an $A^\circ(\Bbbk)$-equivariant bijection between split Cartan subalgebras of $\fg$ and maximal algebraic tori of $A^\circ$.
Its inverse is
\[
 T\longmapsto C_\fg\bigl(\ad^{-1}(\Lie T)\bigr).
\]
\end{corollary}
\begin{proof}
Let $\fh\subseteq \fg$ be a split Cartan and $T$ its associated torus. Since $\Lie T=\ad(\fh_{\mathrm{cl}})$,
Theorem \ref{thm:cartan-correspondence} gives
\[
 C_\fg\bigl(\ad^{-1}(\Lie T)\bigr)
 =C_\fg(\fh_{\mathrm{cl}})=\fh.
\]
  Thus $T$ determines $\fh$ by the stated formula, proving injectivity.
  
  For $a\in A^\circ(\Bbbk)$, preservation of the bracket and of the classical component gives
\[
 \Lie(aTa^{-1})=a\,\ad(\fh_{\mathrm{cl}})\,a^{-1} = \ad\bigl((a(\fh))_{\mathrm{cl}}\bigr).
\]
By uniqueness in Theorem \ref{thm:integration}, $aTa^{-1}$ is therefore the torus assigned to $a(\fh)$, and then the assignment is  equivariant. 
Finally, fixed $\fh$ and its torus $T$, every maximal torus $T'$ of $A^\circ$ is conjugate to $T$ by \cite{M}*{Theorem 17.10}, so it is the torus of the corresponding conjugate of $\fh$.
Hence the assignment is surjective.
\end{proof}

\begin{corollary}\label{cor:normalizers}
Let $\fh\subseteq \fg$ be a split Cartan subalgebra. Then the dimension of $\fh_{\mathrm{cl}}$ and the isomorphism types of the simple factors of $[\fh,\fh]$ are independent of the split Cartan subalgebra. Moreover,
\[
 \{a\in A^\circ(\Bbbk):a(\fh)=\fh\}=N_{A^\circ}(T)(\Bbbk),
\]
where $T$ is the corresponding algebraic torus from Theorem \ref{thm:integration}. Thus the quotient of this stabilizer by $T(\Bbbk)$ is the usual Weyl group of the connected reductive group $A^\circ$.
\end{corollary}
\begin{proof}
Let $\fh_1,\fh_2\subseteq\fg$ be split Cartan subalgebras. By Theorem \ref{thm:cartan-conjugacy}, there exists $a\in A^\circ(\Bbbk)$ such that $a(\fh_1)=\fh_2$. Since $a$ preserves unit-isotypic components, it identifies $(\fh_1)_{\mathrm{cl}}$ with $(\fh_2)_{\mathrm{cl}}$, so their dimensions agree. Since $a$ preserves brackets, it also identifies $[\fh_1,\fh_1]$ with $[\fh_2,\fh_2]$, carrying the simple ideals in Theorem \ref{thm:structure} onto one another up to permutation. Thus their isomorphism types agree as well.

For the stabilizer assertion, the equivariant bijection of Corollary \ref{cor:cartan-algebraic-tori} sends $a(\fh)$ to $aTa^{-1}$ for every $a\in A^\circ(\Bbbk)$. It implies that $a(\fh)=\fh$ if and only if $aTa^{-1}=T$, so the stabilizer is $N_{A^\circ}(T)(\Bbbk)$. Since $T$ is maximal and $A^\circ$ is reductive by Proposition \ref{prop:reductive}, \cite{M}*{Corollary 17.84} gives $C_{A^\circ}(T)=T$. Hence the quotient of the stabilizer by $T(\Bbbk)$ is $N_{A^\circ}(T)(\Bbbk)/C_{A^\circ}(T)(\Bbbk)$, the usual Weyl group.
\end{proof}

\section{On the action of the torus}\label{sec:torus-action}

Fix a split Cartan subalgebra $\fh\subseteq\fg$, put $\ft=\fh_{\mathrm{cl}}$, and let $T\subseteq A$ be the torus of Theorem \ref{thm:integration}. We use its action on $\fg$ to refine the $\ft^*$-decomposition into a grading by the lattice $Q=X^*(T)$, and then prove that its zero component is $\fh$. Later we explore the connection with trace form to get bounds on the dimension of the torus.

\subsection{The lattice grading}\label{subsec:lattice}
To define the $Q$-components, assume $T$ acts on an object $Y=\bigoplus_iL_i\otimes V_i\in\Verp$ through $\rho_i\colon T\to\GL(V_i)$. An element $a\in T(\Bbbk)$ acts by
\[
 a_Y=\bigoplus_i\bigl(\id_{L_i}\otimes\rho_i(a)\bigr)\colon Y\to Y.
\]
For $\chi\in Q$, we define the \emph{character component} by
\[
 Y_\chi\coloneqq\bigcap_{a\in T(\Bbbk)} \ker\bigl(a_Y-\chi(a)\id_Y\bigr).
\]
For a character $\chi\colon T\to\mathbb G_m$, let $d_e\chi$ be its tangent map at the identity of $T$, and define
\[
 d\chi\colon\ft\xrightarrow{\ad}\Lie T
 \xrightarrow{d_e\chi}\Lie\mathbb G_m=\Bbbk.
\]
We use $0_Q$ for the zero character, to distinguish it from $0\in\ft^*$.
\begin{lemma}\label{lem:character-differentials}

\begin{enumerate}[leftmargin=*,label=\rm{(\roman*)}]
\item\label{it:character-grading} The character components of $\fg$ give a \emph{lattice grading}
$\fg=\bigoplus_{\chi\in Q}\fg_\chi$:
\begin{align*}
[\fg_\chi,\fg_\psi] &\subseteq \fg_{\chi+\psi} & \text{for all }\chi,\psi \in Q.
\end{align*}
 \item\label{it:character-differential-action} Under $\ad\colon\ft\xrightarrow{\sim}\Lie T$, the differentiated $T$-action on $\fg$ is the adjoint action of $\ft$. For every $t\in\ft$ and $\chi\in Q$,
$ \left.\ad(t)\right|_{\fg_\chi} = d\chi(t)\id_{\fg_\chi}$.

\item\label{it:character-differential-weights} For each $\alpha \in \ft^*$, the torus decomposition of Definition \ref{def:split-cartan} satisfies
$\fg_\alpha=\bigoplus_{d\chi=\alpha}\fg_\chi$.
\end{enumerate}
\end{lemma}
\begin{proof}
\ref{it:character-grading}
Write $\fg=\bigoplus_iL_i\otimes V_i$, with $T$ acting through $\rho_i\colon T\to\GL(V_i)$. Applying \cite{M}*{Theorem 12.12} to each $\rho_i$ gives
\begin{align*}
V_i&=\bigoplus_{\chi\in Q}(V_i)_\chi, &
 (V_i)_\chi&=\{w\in V_i:\rho_i(a)w=\chi(a)w
 \text{ for every }a\in T(\Bbbk)\}.
\end{align*} 
But on $L_i\otimes V_i$, the maps defining $\fg_\chi$ are $\id_{L_i}\otimes(\rho_i(a)-\chi(a)\id_{V_i})$, hence $\fg_\chi=\bigoplus_iL_i\otimes(V_i)_\chi$. The decompositions of the $V_i$ therefore give $\fg=\bigoplus_{\chi\in Q}\fg_\chi$; in particular, $\fg_{0_Q}=\fg^T$, since $(V_i)_0=V_i^T$. As $T$ acts on $\fg$ by automorphisms, the restriction of $[-,-]$ to $\fg_\chi\otimes\fg_\psi$ satisfies
\begin{align*}
a_\fg\circ[-,-] &= [-,-]\circ(a_{\fg_\chi}\otimes a_{\fg_\psi})
 = ( \chi+\psi)(a)[-,-]  & &\text{for all }a\in T(\Bbbk).
\end{align*}
Thus its image lies in $\fg_{\chi+\psi}$ by the definition of the character component.

\smallskip
\noindent\ref{it:character-differential-action}
Since $T\subseteq A$, its differentiated action on $\fg$ is the inclusion $\Lie T\subseteq\Der_{\Verp}(\fg)$ from Theorem \ref{thm:cartan-conjugacy} \ref{it:cartan-conjugacy-lie}. Composing with $\ad\colon\ft\to\Lie T$ gives the adjoint action of $\ft$.

We now show that this action has weight $d\chi$ on $\fg_\chi$. Each ordinary $T$-module $(V_i)_\chi$ is a direct sum of copies of the
one-dimensional representation $\chi$, by \cite{M}*{Theorem 12.12}. Applying the tangent functor replaces each copy of $\chi$ by
$d_e\chi$; this follows from \cite{M}*{\S 10.7 and 10.19}. Consequently,
\begin{align*}
\left.d_e\rho_i(v)\right|_{(V_i)_\chi}&=d_e\chi(v)\id_{(V_i)_\chi}& \text{for all }&v\in\Lie T.
\end{align*}
On $L_i\otimes V_i$, the $T$-action is $\id_{L_i}\otimes\rho_i$. Taking its tangent map acts only on $\rho_i$, since the factor
$\id_{L_i}$ is constant. Thus the $\Lie T$-action is $\id_{L_i}\otimes d_e\rho_i$. Since $\fg_\chi=\bigoplus_iL_i\otimes(V_i)_\chi$, the ordinary scalar identity therefore gives, for $t\in\ft$,
\[
 \left.\ad(t)\right|_{\fg_\chi} =\bigoplus_i\left(\id_{L_i}\otimes \left.d_e\rho_i(\ad t)\right|_{(V_i)_\chi}\right)=d\chi(t)\id_{\fg_\chi}.
\]

\smallskip
\noindent\ref{it:character-differential-weights}
By \ref{it:character-differential-action}, the restriction of $\ad(t)-\alpha(t)\id_\fg$ to $\fg_\chi$ is the scalar $(d\chi-\alpha)(t)$ times the identity. If $d\chi=\alpha$, all these restrictions vanish.  Otherwise, some $t\in\ft$ makes this scalar non-zero, so the corresponding restriction is invertible. Then the formula follows by taking common kernels in the finite character decomposition of $\fg$.
\end{proof}

By Lemma \ref{lem:character-differentials} \ref{it:character-differential-weights}, $\fh=\fg_0$ is the sum of the $\fg_\chi$ with $d\chi=0$, whereas $\fg^T=\fg_{0_Q}$. To prove that these subobjects coincide, we must exclude non-zero characters with zero differential from the action on $\fh$. We do this using the following lemma.

\begin{lemma}\label{lem:effective-torus}
Let $\fa$ be a Lie algebra in $\Verp$ and $M$ an $\fa$-module with non-degenerate trace form $b$. Suppose a torus $T_0$ acts on $\fa$ and $M$ through group scheme morphisms
\begin{align*}
&\theta\colon T_0\longrightarrow\Aut_{\Verp}(\fa), &
&r\colon T_0\longrightarrow\Aut_{\Verp}(M),
\end{align*}
making the module action $\beta\colon\fa\otimes M\to M$ equivariant. Put $T_1=\operatorname{im}(\theta)$. Then
\[
 \Lie T_1\subseteq\ad(\fa_{\mathrm{cl}})
 \subseteq\Der_{\Verp}(\fa).
\]
Consequently, if $\fa_{\mathrm{cl}}\subseteq Z(\fa)$, then $\theta$ is trivial.
\end{lemma}
\begin{proof}
Put $K=\ker\theta$. As noted in \cite{M}*{\S 12e}, a quotient of a torus is a torus, so $T_1\simeq T_0/K$ is a torus. Write $\theta=\theta_1\circ q$, where $q\colon T_0\to T_1$ is the quotient map and $\theta_1\colon T_1\hookrightarrow\Aut_{\Verp}(\fa)$ is the inclusion.

\smallskip
First we modify $r$ so that it factors through $q$, keeping $\beta$ equivariant.
Applying \cite{M}*{Theorem 12.12} to the multiplicity spaces of $M$ and grouping the $T_0$-character components by their restrictions to $K$ we obtain
\begin{align*}
M&=\bigoplus_{\eta\in X^*(K)}M_\eta, &
\text{where } M_\eta&=\bigoplus_{\substack{\lambda\in X^*(T_0)\\\lambda|_K=\eta}}M_\lambda.
\end{align*}
Each $M_\eta$ is $T_0$-stable. Since $K$ fixes $\fa$, both $\fa\otimes M_\eta$ and $M_\eta$ have $K$-character $\eta$. Equivariance of $\beta$ therefore makes $M_\eta$ an $\fa$-submodule.

For each non-zero $M_\eta$, choose $\lambda_\eta\in X^*(T_0)$ with $M_{\lambda_\eta}\neq0$ and $\lambda_\eta|_K=\eta$. We define a new action $\widetilde r$ on $M$ by twisting $r$ on each summand: For every commutative $\Bbbk$-algebra $R$ let
\[
 \left.\widetilde r(t)\right|_{R\otimes M_\eta}
 =\lambda_\eta(t)^{-1}\left.r(t)\right|_{R\otimes M_\eta}, 
 \quad t\in T_0(R).
\]
Twisting by a character preserves the group law and cancels the $K$-action on $M_\eta$. It also preserves the equivariance of $\beta$, since it multiplies the actions on $\fa\otimes M_\eta$ and $M_\eta$ by the same scalar.

Since $\widetilde r$ is trivial on $K$, it factors uniquely as $\widetilde r=\bar r\circ q$, with $\bar r\colon T_1\to\Aut_{\Verp}(M)$. The map $\beta$ is then equivariant for $\theta_1$ and $\bar r$.

\smallskip
Let $\rho\colon\fa\to\End(M)$ be the representation map corresponding to $\beta$. For each $v\in\Lie T_1$ we set $D_v=(d_e\theta_1)(v)$ and $E_v=(d_e\bar r)(v)$, which are endomorphisms of $\fa$ and $M$, respectively. We claim that
\begin{align}\label{eq:torus-action-derived}
[E_v,-]\circ\rho=\rho\circ D_v \quad \text{for all } v\in\Lie T_1.
\end{align}
As $\beta$ is equivariant, we have that
\begin{align*}
\bar r(s)\circ\beta_R =\beta_R\circ\bigl(\theta_1(s)\otimes_R\bar r(s)\bigr)
\quad \text{for all } s\in T_1(R),
\end{align*}
where $\beta_R$ denotes scalar extension. Now we differentiate this. For $R=\Bbbk[\varepsilon]/(\varepsilon^2)$, represent $v$ by $s_v\in T_1(R)$ reducing to the identity. The definitions of $D_v$ and $E_v$ give $\theta_1(s_v)=\id+\varepsilon D_v$ and $\bar r(s_v)=\id+\varepsilon E_v$. Substituting and comparing coefficients of $\varepsilon$ yields
$$(\id+\varepsilon E_v)\,\beta=\beta\big((\id+\varepsilon D_v)\otimes(\id+\varepsilon E_v)\big)=\beta+\varepsilon\,\beta(D_v\otimes\id+\id\otimes E_v),$$
which is equivalent to \eqref{eq:torus-action-derived}.

\smallskip
Next we show that $D_v$ is inner for each $v\in\Lie T_1$. Since $E_v$ is an endomorphism of $M$ in $\Verp$, the composite
$x\mapsto\tr_M\bigl(E_v\,\rho(x)\bigr)$ is a morphism $\fa\to\one$. As $b$ identifies $\fa$ with $\fa^*$, there is a unique classical element
$a_v\in\fa_{\mathrm{cl}}$ such that, schematically,
\begin{align*}
b(a_v,x)&=\tr_M\bigl(E_v\,\rho(x)\bigr) \qquad \text{for all }x\in \fa.
\end{align*}
For $x,y\in\fa$, invariance of $b$, the definition of $a_v$, Remark~\ref{rem:trace-ciclicity}, and \eqref{eq:torus-action-derived} give
\begin{align*}
b([a_v,x],y) &= b(a_v,[x,y])=\tr_M\bigl(E_v[\rho(x),\rho(y)]\bigr) =\tr_M\bigl([E_v,\rho(x)]\,\rho(y)\bigr)
\\ &= \tr_M\bigl(\rho(D_vx)\,\rho(y)\bigr)=b(D_v(x),y).
\end{align*}
Since $b$ is non-degenerate, $D_v=\ad(a_v)$. As $D_v=(d_e\theta_1)(v)$, this proves $\Lie T_1\subseteq\ad(\fa_{\mathrm{cl}})$.

\smallskip
Finally, if $\fa_{\mathrm{cl}}\subseteq Z(\fa)$, then $d_e\theta_1=0$. Since $\theta_1$ is a closed immersion, $d_e\theta_1$ is injective by \cite{M}*{\S 10.14}, so $\Lie T_1=0$. Hence $T_1=1$ and $\theta$ is trivial.
\end{proof}

\begin{theorem}\label{thm:lattice}
The character grading of $\fg$ has the following properties.
\begin{enumerate}[leftmargin=*,label=\rm{(\roman*)}]
 \item\label{it:lattice-zero} We have $\fg_{0_Q}=\fg^T=\fh$.
 \item\label{it:lattice-support} The characters $\chi$ with $\fg_\chi\neq0$ generate $Q$, and
 $\operatorname{rank}Q=\dim_\Bbbk\ft$.
 \item\label{it:lattice-weights} The map $d\colon Q\to\ft^*$ has kernel $pQ$, and
 $\fg_\chi=0$ for every non-zero $\chi\in pQ$.
 \item\label{it:lattice-pairing} The Killing form is non-degenerate on $\fg_\chi \otimes \fg_{-\chi}$ and vanishes on $\fg_\chi\otimes\fg_\psi$ if $\chi+\psi\neq0$.
 \item\label{it:lattice-modules} Each $\fg_\chi$ is an $\fh$-submodule of $\fg$ on which $\ft$ acts through $d\chi$.
\end{enumerate}
\end{theorem}

\begin{proof}
\ref{it:lattice-zero}
It follows from Lemma \ref{lem:character-differentials} \ref{it:character-differential-weights} that  $\fh=\bigoplus_{d\chi=0}\fg_\chi$ is $T$-stable and contains $\fg^T=\fg_{0_Q}$. 
The bracket $\fh\otimes\fg\to\fg$ is $T$-equivariant and makes $\fg$ an $\fh$-module with trace form $K_{\fg}|_\fh$. By Theorem \ref{thm:structure}, this form is non-degenerate and $\fh_{\mathrm{cl}}=\ft\subseteq Z(\fh)$. Applying Lemma \ref{lem:effective-torus} to $\fa=\fh$ and $M=\fg$ therefore shows that $T$ fixes $\fh$, proving $\fh=\fg^T$.

\smallskip
\noindent\ref{it:lattice-support}
Let $Q'\subseteq Q$ be generated by the characters occurring in $\fg$. On the multiplicity spaces, the kernel of the $T$-action is the common kernel of these characters, hence $D(Q/Q')$ by \cite{M}*{Theorem 12.9(a),(b)}. Since $T\subseteq A$ acts faithfully, $D(Q/Q')=1$, so $Q'=Q$. Finally, $\operatorname{rank}Q=\dim T=\dim_\Bbbk\ft$ by Theorem \ref{thm:integration}.

\smallskip
\noindent\ref{it:lattice-weights} Choose coordinates $T\simeq\mathbb G_m^r$. A character $\chi(z_1,\ldots,z_r)=\prod_jz_j^{n_j}$ has differential
\[
 d_e\chi(v_1,\ldots,v_r)=\sum_j\overline{n_j}v_j,
\]
where $\overline{n_j}$ is the image of $n_j$ in $\Bbbk$. Thus $d_e\chi=0$ exactly when $\chi\in pQ$. Composing with $\ad\colon\ft\xrightarrow{\sim}\Lie T$ gives $\ker d=pQ$. Applying Lemma \ref{lem:character-differentials} \ref{it:character-differential-weights} with $\alpha=0$ and using \ref{it:lattice-zero}, we obtain $\fg_{0_Q}=\bigoplus_{\chi\in pQ}\fg_\chi$. Since the character decomposition is direct, $\fg_\chi=0$ for $0\neq\chi\in pQ$.

\smallskip
\noindent\ref{it:lattice-pairing} Automorphisms preserve the Killing form, so $K_{\fg}\colon\fg\otimes\fg\to\one$ is $T$-equivariant. Since $\one$ has character zero, its restriction to $\fg_\chi\otimes\fg_\psi$ vanishes when $\chi+\psi\neq0$. Non-degeneracy of $K_{\fg}$ then identifies each $\fg_\chi$ with $(\fg_{-\chi})^*$, proving the assertion about the opposite pairings.

\smallskip
\noindent\ref{it:lattice-modules} By \ref{it:lattice-zero} and bracket compatibility from Lemma \ref{lem:character-differentials} \ref{it:character-grading}, we have
\[
 [\fh,\fg_\chi]=[\fg_{0_Q},\fg_\chi]\subseteq\fg_\chi.
\]
The assertion about the $\ft$-action is Lemma \ref{lem:character-differentials} \ref{it:character-differential-action}.
\end{proof}

\subsection{Tori and trace forms}\label{subsec:trace-degenerations}
Now we extend Lemma \ref{lem:effective-torus} to torus actions for which no compatible action on the trace representation is given. This yields a bound on the dimension of such tori and rules out nontrivial lattice gradings on invariantless Lie algebras with non-degenerate trace form.

\smallskip
In this subsection, $\fa$ is a Lie algebra in $\Verp$ equipped with a restricted structure on $\fa_{\mathrm{cl}}$ satisfying $(\ad x)^p=\ad(x^{[p]})$ on $\fa$. 

\begin{remark}\label{rem:finite-restricted-enveloping}
The restricted enveloping algebra
\[
 u(\fa)=U(\fa)/(x^p-x^{[p]}\colon x\in\fa_{\mathrm{cl}})
\]
has finite length. Indeed, choose a basis $x_1,\ldots,x_d$ of $\fa_{\mathrm{cl}}$ and write $\fa=\one^{\oplus d}\oplus\fa_{\mathrm{nc}}$. The tensor-degree filtration gives a surjection
\[
 \Bbbk[x_1,\ldots,x_d]/(x_1^p,\ldots,x_d^p)\otimes S(\fa_\mathrm{nc})
 \twoheadrightarrow\operatorname{gr}u(\fa).
\]
Since $S(\fa_\mathrm{nc})$ is finite, the source has finite length, and hence so does $u(\fa)$, as noted in \cite{ACEOPS}*{Theorem~6.11}.
\end{remark}

An $\fa$-module $\rho\colon\fa\to\End(M)$ is called \emph{restricted} if $\rho(x)^p=\rho(x^{[p]})$ for $x\in\fa_{\mathrm{cl}}$. These are precisely the $u(\fa)$-modules. A restricted automorphism preserves the operation on $\fa_{\mathrm{cl}}$.

\begin{proposition}\label{prop:restricted-trace-tori}
Suppose $\fa$ has a finite restricted representation with non-degenerate trace form. If a torus $T_0$ acts faithfully on $\fa$ by restricted automorphisms, then
\[
 \Lie T_0\subseteq\ad(\fa_{\mathrm{cl}}).
\]
If $T_0$ fixes a subalgebra $\fb\subseteq\fa$ pointwise, then
\[
 \dim T_0\leq\dim_\Bbbk\ad\bigl(C_{\fa_{\mathrm{cl}}}(\fb)\bigr).
\]
\end{proposition}
\begin{proof}
Let $\theta\colon T_0\to\Aut_{\Verp}(\fa)$ be the action. Since it is faithful, $\theta$ is a closed immersion, so $d_e\theta$ is injective by \cite{M}*{\S 10.14}. We identify $\Lie T_0$ with its image $d_e\theta(\Lie T_0)$ in $\Der_{\Verp}(\fa)$, and write $D_v=d_e\theta(v)$ for $v\in\Lie T_0$.

Let $N$ be the given restricted representation, and let $M$ be the direct sum of the composition factors of $N$ as a $u(\fa)$-module. Since $N\in\Verp$, it has finite length, and $M$ is again restricted. For $x,y\in\fa$, the endomorphism $\rho(x)\rho(y)$ preserves a composition series of $N$. The trace is additive in short exact sequences (see the proof of \cite{ACEOPS}*{Lemma 4.8}), so the trace forms of $N$ and $M$ coincide. In particular, $M$ has non-degenerate trace form $b$.

Choose $T_0\simeq\mathbb G_m^r$ with coordinate subtori $T_1,\ldots,T_r$, and fix $j$. By \cite{M}*{Theorem 12.12}, applied to multiplicity spaces, the $T_j$-action on $\fa$ gives a $\mathbb Z$-grading of $\fa$, which extends to $U(\fa)$. Since $T_j$ acts by restricted automorphisms, we have $t\cdot(x^p-x^{[p]})=(t\cdot x)^p-(t\cdot x)^{[p]}$ for every $x\in\fa_{\mathrm{cl}}$, $t\in T_j$. Hence the defining ideal of $u(\fa)$ is $T_j$-stable, and $u(\fa)$ inherits a $\mathbb Z$-grading. By Remark~\ref{rem:finite-restricted-enveloping}, $u(\fa)$ is a $\mathbb Z$-graded algebra in $\Verp$.

By \cite{ACEOPS}*{Lemma 6.16}, each simple summand of $M$ admits a grading compatible with that of $u(\fa)$. Their direct sum defines a $T_j$-action on $M$ making  $u(\fa)\otimes M\to M$ equivariant. Since $\fa\to u(\fa)$ is $T_j$-equivariant, so is the module action $\fa\otimes M\to M$.

Lemma~\ref{lem:effective-torus}, applied to $T_j$ acting on $\fa$ through $\theta|_{T_j}$ and on $M$ as before gives $\Lie T_j \subseteq\ad(\fa_{\mathrm{cl}})$. Since $\Lie T_0=\bigoplus_j\Lie T_j$ and $d_e\theta$ is linear, this proves $\Lie T_0\subseteq\ad(\fa_{\mathrm{cl}})$.

Suppose that $T_0$ fixes $\fb$ pointwise. Differentiating, we get $D_v|_{\fb}=0$ for all $v\in\Lie T_0$, and by the last statement,  $D_v=\ad(a_v)$ for some $a_v\in\fa_{\mathrm{cl}}$. Hence, $[a_v,\fb]=0$, that is, $a_v\in C_{\fa_{\mathrm{cl}}}(\fb)$. Thus $\Lie T_0 \subseteq\ad\bigl(C_{\fa_{\mathrm{cl}}}(\fb)\bigr)$. As $d_e\theta$ is injective and $T_0$ is smooth, we have that 
\begin{align*}
\dim T_0=\dim\Lie T_0\leq\dim_\Bbbk\ad\bigl(C_{\fa_{\mathrm{cl}}}(\fb)\bigr),
\end{align*}
and the statement follows.
\end{proof}

\begin{corollary}\label{prop:no-grading}
Let $\fa$ be an invariantless Lie algebra with a non-degenerate trace form. Then any grading by a free abelian group of finite rank is trivial.

In particular, if $\fg$ is strongly semisimple and $\fh$ is a split Cartan subalgebra, then each simple summand $\fs_i$ in Theorem \ref{thm:structure}, as well as $\fh_{\mathrm{nc}}=[\fh,\fh]$, admits no non-trivial gradings by free abelian groups of finite rank.
\end{corollary}
\begin{proof}
As $\fa_{\mathrm{cl}}=0$, the restrictedness condition is vacuous and we can apply Proposition \ref{prop:restricted-trace-tori} to the image of the grading torus: this image has dimension zero, hence is trivial.
\end{proof}

\section{The character root spaces}
\label{sec:adjoint-module}

In this section we return to $\fg,\fh,T$ and the character grading of Theorem \ref{thm:lattice}. Our goal is to prove that every non-zero component  $\fg_\chi$ with $\chi\neq0$ is a simple $\fh$-module. When $\fg$ is classical, it is identified with $\Lie A^\circ$, where $A^\circ$ is reductive. 
Hence its  root spaces are one-dimensional by \cite{M}*{Theorem 21.11(a),(b)}, thus simple over $\fh=\ft$.

In general, however, Theorem \ref{thm:cartan-conjugacy} gives $\Lie A^\circ\simeq\fg_{\mathrm{cl}}.$ 
Thus the classical root-space theorem describes only the classical part of $\fg$ and does not determine components
with no unit summand. To study the full objects $\fg_\chi$, we will instead use the idea of Lie algebra contractions, following \cite{Seg} and \cite{IW}.

\subsection{Contractions and specializations}\label{sec:contractions}

In this subsection we degenerate a Lie algebra by rescaling its bracket along a one-parameter family of automorphisms of its underlying object. The resulting \emph{specialization} is again a Lie algebra in $\Verp$. Under the hypotheses of Lemma~\ref{lem:trace-specialization}, it inherits a non-degenerate trace form, allowing us to apply
Proposition~\ref{prop:restricted-trace-tori}.

Throughout, $\fa$ is a Lie algebra in $\Verp$. The construction has three steps.

\begin{enumerate}[leftmargin=20pt]
\item \emph{Rescalings:} Fix a decomposition $\fa=\bigoplus_iU_i$ in $\Verp$ and integers $w_i$, called \emph{weights}. For $s\in\Bbbk^\times$, put
\[ F_s=\bigoplus_i s^{w_i}\id_{U_i}\colon\fa\longrightarrow\fa . \]
Then $F_1=\id$ and $F_sF_t=F_{st}$, so $s\mapsto F_s$ is a one-parameter subgroup of the automorphism group of the underlying object of $\fa$. In general, $F_s$ does not preserve the bracket.

\item \emph{Transported brackets} For $s\neq0$, define
\[
[-,-]_s=F_s^{-1}\circ[-,-]\circ(F_s\otimes F_s).
\]
Since $F_s$ is an automorphism of the underlying object, all the axioms of a Lie algebra are transported along it. For instance, antisymmetry and Jacobi identity follow easily, and $F_s$ induces an isomorphism of filtered algebras $U(\fa,[-,-]_s)\cong U(\fa,[-,-])$. Hence $(\fa,[-,-]_s)$ is a Lie algebra, and $F_s\colon(\fa,[-,-]_s)\to(\fa,[-,-])$ is an isomorphism of Lie algebras.

\item\label{it:contraction-specialization} \emph{Specialization:} For a component $U_i\otimes U_j\to U_k$ in $\fa\otimes\fa \to \fa$, the input scaling contributes $s^{w_i+w_j}$ and the inverse output scaling contributes $s^{-w_k}$. Thus this component of the original bracket is multiplied by $s^{w_i+w_j-w_k}$. Suppose that
\begin{align}\label{eq:specialization-condition}
w_i+w_j-w_k\geq0\quad\text{whenever }[-,-]_{ij}^{k}\neq0 .
\end{align}
Then $[-,-]_s$ is polynomial in $s$, and we denote by $[-,-]_0$ its value at $s=0$. In other words, $[-,-]_0$ keeps exactly the components with $w_i+w_j=w_k$. We call $\fa_0=(\fa,[-,-]_0)$ the \emph{specialization} of $\fa$.

Antisymmetry, the Jacobi identity and the $p$-Jacobi identity are polynomial identities in the bracket. They hold for every $s\neq0$, and $\Bbbk$ is infinite, so they also hold at $s=0$. By \cite{E}*{Theorem 6.6}, the $p$-Jacobi identity implies the PBW property in $\Verp$, so $\fa_0$ is again a Lie algebra.
\end{enumerate}

\smallskip
Assume that $\fa_{\mathrm{cl}}$ carries a restricted operation $x\mapsto x^{[p]}$ with $(\ad x)^p=\ad(x^{[p]})$ on $\fa$. Since $F_s$ is a morphism in $\Verp$, it preserves the isotypic component $\fa_{\mathrm{cl}}$, and we transport the $p$-operation along it:
\begin{align*}
x^{[p]_s}&=F_s^{-1}\bigl((F_sx)^{[p]}\bigr),&  &x\in\fa_{\mathrm{cl}},\ s\neq0.
\end{align*}
Since $F_s$ is an isomorphism, $[p]_s$ is a restricted operation on $(\fa,[-,-]_s)$. We say that $[p]_s$ is \emph{polynomial in $s$} if $x^{[p]_s}\in\Bbbk[s]\otimes\fa_{\mathrm{cl}}$ for every $x\in\fa_{\mathrm{cl}}$. In that case, we write $x^{[p]_0}$ for its value at $s=0$.
The axioms of a restricted operation are again polynomial identities: Frobenius homogeneity $(cx)^{[p]}=c^px^{[p]}$, the Jacobson formula for $(x+y)^{[p]}$, and $\ad(x^{[p]})=(\ad x)^p$. Therefore $[p]_0$ is a restricted operation on $(\fa_0)_{\mathrm{cl}}$ compatible with the adjoint action of $\fa_0$.

\smallskip
The next lemma shows that a non-degenerate trace form survives specialization,
provided that it is preserved by the rescalings.

\begin{lemma}\label{lem:trace-specialization}
Assume that $[-,-]_s$ and $[p]_s$ are polynomial in $s$. Let $\rho\colon\fa\to\End(M)$ be a finite restricted representation whose trace form
$b$ satisfies
\[
b\circ(F_s\otimes F_s)=b\qquad\text{for all }s\neq0 .
\]
Then $(\fa_0, [p]_0)$ has a finite restricted representation $\rho_0\colon\fa_0\to\End(M_0)$ whose trace form is $b$. In
particular, if $b$ is non-degenerate, so is the trace form of $\rho_0$.
\end{lemma}

The natural candidate for $\rho_0$ is the limit of the family
$\rho\circ F_s$. This family need not have a limit as $s\to0$, because $F_s$ may
involve negative powers of $s$. We therefore replace $M$ by a lattice that is
stable under the whole family. The finiteness of the restricted enveloping
algebra ensures that such a lattice exists.

\begin{proof}
For an object $X=\bigoplus_iL_i\otimes V_i$ of $\Verp$ and a commutative $\Bbbk$-algebra $S$, write $S\otimes X=\bigoplus_iL_i\otimes(S\otimes_\Bbbk V_i)$. We call the $S$-modules $S\otimes V_i$ the \emph{multiplicity modules} of $S\otimes X$.

\smallskip
Put $R=\Bbbk[s]$ and $K=\Bbbk(s)$. Let $\fa_R=R\otimes\fa$, with the $R$-bilinear bracket $[-,-]_s$, which is defined over $R$ by hypothesis. The operation $[p]_s$ is defined over $R$ on $\fa_{\mathrm{cl}}$ by hypothesis. By Frobenius homogeneity and the Jacobson formula, it
extends to $R\otimes\fa_{\mathrm{cl}}$. The axioms of a Lie algebra with a restricted operation hold over $R$, since they hold over $K$ and $R\to K$ is injective. Evaluation at $s=0$ identifies $\fa_R/s\fa_R$ with the underlying object of $\fa$. Under this identification, the bracket and the $p$-operation become $[-,-]_0$ and $[p]_0$, so $\fa_R/s\fa_R\cong\fa_0$ as restricted Lie algebras.

Let $u_R$ be the restricted enveloping algebra of $\fa_R$. The argument of Remark~\ref{rem:finite-restricted-enveloping} works over $R$ and gives a surjection
\[
R[x_1,\ldots,x_d]/(x_1^p,\ldots,x_d^p)\otimes S(\fa_{\mathrm{nc}}) \twoheadrightarrow\operatorname{gr}u_R .
\]
Hence the multiplicity modules of $u_R$ are finitely generated over $R$.

\smallskip
Put $M_R=R\otimes M$ and $M_K=K\otimes M$, and let $\rho_K$ be the scalar extension of $\rho$. Since $F_s$ is a Lie algebra isomorphism, the composite
\[
\rho_s=\rho_K\circ F_s\colon(\fa_K,[-,-]_s)\longrightarrow\End_K(M_K)
\]
is a representation. It is restricted, since $\rho_s(x)^p=\rho_K\bigl((F_sx)^{[p]}\bigr)=\rho_s\bigl(x^{[p]_s}\bigr)$ for all
$x\in\fa_{\mathrm{cl}}$. Hence $u_R$ acts on $M_K$. In general this action does not preserve $M_R$, because $F_s$ may involve negative powers of $s$. We therefore consider the $u_R$-submodule generated by $M_R$:
\[
N_R:=u_R\cdot M_R\subseteq M_K .
\]
It has the following properties:
\begin{itemize}[leftmargin=15pt]
\item its multiplicity modules are finitely generated, since
$N_R$ is the image of $u_R\otimes_R M_R\to M_K$, and torsion-free, since $N_R\subseteq M_K$;
\item they are free, since $R$ is a principal ideal domain;
\item $M_R\subseteq N_R$, and hence $K\otimes_RN_R=M_K$, since $u_R$ is unital.
\end{itemize}
In particular, the multiplicity modules of $N_R$ are free of the same ranks as the multiplicity spaces of $M$. Moreover, $\fa_R$ acts on $N_R$ through $\fa_R\to u_R$. Set $M_0=N_R/sN_R$. Then $M_0$ has the same multiplicities as $M$, so it is finite. Notice that the action of $\fa_R$ on $N_R$ descends to an action $\rho_0$ of $\fa_R/s\fa_R\cong\fa_0$ on $M_0$, and the restrictedness relations descend as well.

\smallskip
Since the multiplicity modules of $N_R$ are free, the trace form 
\[
b_{N_R}\colon\fa_R\otimes_R\fa_R\longrightarrow R,\qquad x\otimes y\longmapsto\tr_{N_R}\bigl(\rho_s(x)\rho_s(y)\bigr),
\]
is defined over $R$. After extending scalars to $K$, it becomes the trace form of $\rho_s$ on $M_K$. Schematically, that trace form is
$\tr_{M_K}\bigl(\rho_K(F_sx)\rho_K(F_sy)\bigr)=b(F_sx,F_sy)=b(x,y)$. Since $R\to K$ is injective, it follows that $b_{N_R}=R\otimes b$.

Traces on free modules commute with reduction modulo $s$. Therefore the trace form of $\rho_0$ on $M_0$ is the reduction of $b_{N_R}$, namely $b$.
\end{proof}

\subsection{Torus bounds after specialization} \label{subsec:torus-bounds}

We return to the case of $\fg$ strongly semisimple, its split Cartan subalgebra $\fh$, and the character grading of Theorem \ref{thm:lattice}. Choose a finite set $\Sigma\subseteq Q\setminus\{0\}$ such that $\Sigma=-\Sigma$, with $\fg_\xi\neq0$ for every $\xi\in\Sigma$, and suppose that
\[
L=\fh\oplus \bigoplus_{\xi\in\Sigma}\fg_\xi
\]
is a subalgebra. We use Lemma \ref{lem:trace-specialization} to retain a non-degenerate trace form after rescaling $L$. This will allow us to apply Proposition \ref{prop:restricted-trace-tori} to tori fixing $\fh$ pointwise in the specialization.

\begin{lemma}\label{lem:root-contraction}
Assume $F_s$ are rescalings of $L$ such that 
\[
(K_{\fg}|_L)\circ(F_s\otimes F_s)=K_{\fg}|_L,\qquad F_s|_\fh=\id_\fh,\qquad
 F_s(\fg_\xi)=\fg_\xi\qquad( s\neq 0,\, \xi\in\Sigma).
\]
If the transported bracket  $[-,-]_s\colon L\otimes L\to L$  extends polynomially to $s=0$, then:
\begin{enumerate}[leftmargin=*,label=\rm{(\roman*)}]
\item\label{it:root-contraction-trace}
$L_{\mathrm{cl}}$ is a restricted subalgebra of $\fg_{\mathrm{cl}}$.
Its transported $p$-operation extends polynomially to $s=0$, and $L_0$ has a finite restricted representation with trace form $K_{\fg}|_L$.
\item\label{it:root-contraction-bound}
Every torus $T_0$ acting faithfully on $L_0$ by restricted automorphisms that fix $\fh$ pointwise satisfies
\[
 \dim T_0 \leq \dim_\Bbbk\operatorname{span}\{d\xi:\xi\in\Sigma\}.
\]
\end{enumerate}
\end{lemma}
\begin{proof}
\ref{it:root-contraction-trace}
We will apply Lemma \ref{lem:trace-specialization} to the adjoint representation of $L$ on $\fg$. Its trace form $K_{\fg}|_L$ is non-degenerate: its restriction to $\fh$ is non-degenerate by Theorem \ref{thm:structure}, and to $\fg_\chi \otimes \fg_{-\chi}$ by Theorem \ref{thm:lattice} \ref{it:lattice-pairing} since $\Sigma=-\Sigma$.

To check that $L_{\mathrm{cl}}$ is restricted, we notice that the $p$-operation on $\fg_{\mathrm{cl}}$ is equivariant under $T$ by the uniqueness in Lemma \ref{lem:restricted}. For each $\xi\in\Sigma$ and $x\in(\fg_\xi)_{\mathrm{cl}}$, we have that  $x^{[p]}\in(\fg_{p\xi})_{\mathrm{cl}}$. Since $p\xi$ is a non-zero element of $pQ$, Theorem \ref{thm:lattice} \ref{it:lattice-weights} gives $x^{[p]}=0$. For non-homogeneous elements, we use the classical Jacobson formula \cite{J}*{pp.~187--188}:
\[
 (x+y)^{[p]}=x^{[p]}+y^{[p]}+\sum_{i=1}^{p-1}s_i(x,y)
 \qquad(x,y\in\fg_{\mathrm{cl}}),
\]
where $s_i(x,y)$ is a fixed linear combination of iterated brackets in $x$ and $y$. Since $L_{\mathrm{cl}}$ is a Lie subalgebra and $\ft=\fh_{\mathrm{cl}}$ is restricted, repeated application of this formula shows that $L_{\mathrm{cl}}$ is closed under the $p$-operation. 
Thus the adjoint representation of $L$ on $\fg$ is restricted.

Since $F_s$ fixes $\fh$ and preserves each $\fg_\xi$, the transported $p$-operation $[p]_s$ agrees with $[p]$ on $\ft$ and vanishes on each $(\fg_\xi)_{\mathrm{cl}}$. The Jacobson formula determines its values on sums in terms of these values and iterated brackets $[-,-]_s$.
Then $[p]_s$ is polynomial in $s$, so Lemma \ref{lem:trace-specialization} gives the claimed representation of $L_0$.

\smallskip
\ref{it:root-contraction-bound}
We compute the centralizer needed to apply Proposition \ref{prop:restricted-trace-tori} to $L_0$ and $\fh$. Since $F_s$ fixes $\fh$ and preserves each $\fg_\xi$, the bracket on $\fh$ and the scalar action of $\ft$ on each component are unchanged. Thus, writing $\ad_{L_0}$ for the adjoint action on $L_0$, Theorem \ref{thm:lattice} \ref{it:lattice-modules} gives
\begin{align}\label{eq:root-contraction-action}
 \left.\ad_{L_0}(t)\right|_\fh&=0, &
 \left.\ad_{L_0}(t)\right|_{\fg_\xi} &= d\xi(t)\id_{\fg_\xi}, &
 \text{for each } & t\in\ft,\ \xi\in\Sigma.
\end{align}
Each $d\xi$ is non-zero by Theorem \ref{thm:lattice} \ref{it:lattice-weights}, so $C_{L_0}(\ft)=\fh$. A classical element centralizing $\fh$ must therefore lie in $\fh_{\mathrm{cl}}=\ft$.
Conversely, $\ft$ centralizes $\fh$. Hence $C_{(L_0)_{\mathrm{cl}}}(\fh)=\ft$.

Equation~\eqref{eq:root-contraction-action} also shows that the kernel of $\ad_{L_0}|_\ft$ is $\bigcap_{\xi\in\Sigma}\ker d\xi$.
Applying Proposition \ref{prop:restricted-trace-tori} with the trace form of \ref{it:root-contraction-trace} now gives
\[
 \dim T_0\leq\dim\ad_{L_0}(\ft) = \dim_\Bbbk\operatorname{span}\{d\xi:\xi\in\Sigma\},
\]
as required.
\end{proof}

\subsection{Simplicity of the character components}

Here we prove $\fh$-simplicity of every non-zero component $\fg_\chi$ with $\chi\neq0$. The proof applies \Cref{lem:root-contraction} \ref{it:root-contraction-bound} to the subalgebra $L=\bigoplus_{k\in\mathbb Z}\fg_{k\chi}$ to bound the dimension of the relevant tori by one. It then lands a contradiction by using a hypothetical proper $\fh$-submodule of $\fg_\chi$ to produce a specialization of $L$ with a two-dimensional torus.

The rescalings will be defined by the degrees of a filtration of $L$. For the transported bracket to be polynomial, we need the bracket to respect the filtration; for the rescalings to preserve $K_{\fg}$, we need the orthogonal complement of each term to be again a term. The following lemma constructs such a filtration.

\begin{lemma}\label{lem:dual-filtration}
Let $\fa$ be a Lie algebra in $\Verp$ and $M$ an $\fa$-module with non-degenerate trace form $b$. Let $\fq\subseteq\fa$ be a subalgebra such that $\mathfrak u\coloneqq\fq^\perp$ is contained in $\fq$.
\begin{enumerate}[leftmargin=*,label=\rm{(\roman*)}]
\item\label{it:dual-filtration-ideal} The subobject $\mathfrak u$ is an ideal of $\fq$.
\item\label{it:dual-filtration-bracket} Suppose that $\mathfrak u$ is nilpotent. Let $C^\bullet$ be its lower central series, $C^1=\mathfrak u$ and $C^{m+1}=[\mathfrak u,C^m]$, and put
\[
\mathcal F^m=C^m\quad(m\geq1),\qquad\mathcal F^m=(C^{1-m})^\perp\quad(m\leq0).
\]
Then $\mathcal F^\bullet$ is a finite decreasing filtration of $\fa$ with $\mathcal F^0=\fq$, and for all $i,j,m\in\mathbb Z$,
\begin{align*}
(\mathcal F^m)^\perp&=\mathcal F^{1-m}, & [\mathcal F^i,\mathcal F^j]&\subseteq\mathcal F^{i+j}.
\end{align*}
\end{enumerate}
\end{lemma}
\begin{proof}
\ref{it:dual-filtration-ideal}
Invariance of $b$ gives $b([\mathfrak u,\fq],\fq)=b(\mathfrak u,[\fq,\fq])=0$, so $[\mathfrak u,\fq]\subseteq\fq^\perp=\mathfrak u$.

\smallskip
\noindent\ref{it:dual-filtration-bracket}
The filtration is decreasing because $C^{m+1}\subseteq C^m$ and $\mathfrak u\subseteq\fq$, and it is finite because $\mathfrak u$ is nilpotent. Moreover, $\mathcal F^0=\mathfrak u^\perp=\fq$, and $(\mathcal F^m)^\perp=\mathcal F^{1-m}$ by definition.

Put $l=1-i-j$, so that $\mathcal F^{i+j}=(\mathcal F^l)^\perp$. Then $[\mathcal F^i,\mathcal F^j]\subseteq\mathcal F^{i+j}$ means that $b([\mathcal F^i,\mathcal F^j],\mathcal F^l)=0$, and by invariance of $b$ this condition is symmetric in $i$, $j$, $l$. Since $i+j+l=1$, two of these integers are $\geq1$ or two of them are $\leq0$. Hence it suffices to prove the inclusion for $i,j\geq1$ and for $i,j\leq0$. For $i,j\geq1$, it is the inclusion $[C^i,C^j]\subseteq C^{i+j}$ for the lower central series.

\smallskip
For each $r\geq0$ we set $E_r\coloneqq\mathcal F^{-r}=(C^{r+1})^\perp$, so that $E_0=\fq$. It remains to prove that $[E_i,E_j]\subseteq E_{i+j}$ for all $i,j\geq0$. Let $X\subseteq\fa$ be a subobject and $r\geq1$. By invariance of $b$, $[\mathfrak u,X]$ is orthogonal to $C^r$ if and only if $X$ is orthogonal to $[\mathfrak u,C^r]=C^{r+1}$, that is,
\begin{equation}\label{eq:dual-filtration-step}
X\subseteq E_r\quad\text{if and only if}\quad[\mathfrak u,X]\subseteq E_{r-1}.
\end{equation}
We argue by induction on $i+j$. If $i=j=0$, the claim holds because $\fq$ is a subalgebra. Let $i+j\geq1$. By \eqref{eq:dual-filtration-step}, it suffices to show that $[\mathfrak u,[E_i,E_j]]\subseteq E_{i+j-1}$. By the Jacobi identity,
\[
[\mathfrak u,[E_i,E_j]]\subseteq[[\mathfrak u,E_i],E_j]+[E_i,[\mathfrak u,E_j]].
\]
The two terms are exchanged by swapping $i$ and $j$, so it suffices to consider the first. If $i\geq1$, then $[\mathfrak u,E_i]\subseteq E_{i-1}$ by \eqref{eq:dual-filtration-step}, and the inductive hypothesis gives $[E_{i-1},E_j]\subseteq E_{i+j-1}$. If $i=0$, then $j\geq1$ and $[\mathfrak u,E_0]\subseteq\mathfrak u$ by \ref{it:dual-filtration-ideal}, so the first term lies in $[\mathfrak u,E_j]\subseteq E_{j-1}$, again by \eqref{eq:dual-filtration-step}. This completes the induction.
\end{proof}

\begin{theorem}\label{thm:root-modules}
In the setting of Theorem \ref{thm:lattice}, every $\chi\in Q=X^*(T)$ with $\chi\neq0$ and $\fg_\chi\neq0$ gives a simple $\fh$-module $\fg_\chi$.
Consequently, the restriction of the adjoint representation to $\fh$ is semisimple. For every non-zero $\alpha\in\ft^*$, the $\ft^*$-weight space $\fg_\alpha$ is a direct sum of simple character components.
\end{theorem}

\begin{proof}
Fix $\chi\neq0$ with $\fg_\chi\neq0$, and suppose there is an $\fh$-submodule $0\neq N\subsetneq\fg_\chi$. Let $\Sigma$ be the set of characters $k\chi$ with $k\neq0$ and $\fg_{k\chi}\neq0$. It is finite, and $\Sigma=-\Sigma$ by Theorem \ref{thm:lattice} \ref{it:lattice-pairing}. By Lemma \ref{lem:character-differentials} \ref{it:character-grading} and Theorem \ref{thm:lattice} \ref{it:lattice-zero},
\[
L=\fh\oplus\bigoplus_{\xi\in\Sigma}\fg_\xi=\bigoplus_{k\in\mathbb Z}\fg_{k\chi}
\]
is a subalgebra of $\fg$. By Theorem \ref{thm:lattice} \ref{it:lattice-pairing}, $K_{\fg}|_L$ is non-degenerate and pairs $\fg_{k\chi}$ with $\fg_{-k\chi}$. We write $\perp$ for orthogonal complements in $L$ with respect to $K_{\fg}|_L$, and $L^\pm=\bigoplus_{\pm k>0}\fg_{k\chi}$.

\smallskip
We first enlarge $\fh\oplus L^+$ to a subalgebra of $L$ whose orthogonal complement meets $\fg_\chi$ in $N$. Let $N'\subseteq\fg_{-\chi}$ be the annihilator of $N$ under $K_{\fg}$. Invariance of $K_{\fg}$ shows that $N'$ is an $\fh$-submodule. Since $K_{\fg}$ pairs $\fg_\chi$ and $\fg_{-\chi}$ perfectly, $N$ is the annihilator of $N'$ in $\fg_\chi$. Let $\mathfrak r\subseteq L^-$ be the Lie subalgebra generated by $N'$. Thus $\mathfrak r=\bigoplus_{k\geq1}\mathfrak r_k$, where
\[
\mathfrak r_1=N',\qquad\mathfrak r_{k+1}=[N',\mathfrak r_k]\subseteq\fg_{-(k+1)\chi},
\]
and each $\mathfrak r_k$ is $\fh$-stable. We claim that
\[
\fq=\fh\oplus L^+\oplus\mathfrak r
\]
is a subalgebra of $L$. It suffices to show that $[\fg_{j\chi},\mathfrak r_k]\subseteq\fq$ for $j,k\geq1$. If $j\geq k$, this bracket lies in $\fh\oplus L^+$. For $j<k$, we prove that $[\fg_{j\chi},\mathfrak r_k]\subseteq\mathfrak r_{k-j}$ by induction on $k$. There is nothing to prove for $k=1$. For $1\leq j\leq k$, the Jacobi identity gives
\[
[\fg_{j\chi},\mathfrak r_{k+1}]\subseteq[[\fg_{j\chi},N'],\mathfrak r_k]+[N',[\fg_{j\chi},\mathfrak r_k]].
\]
Here $[\fg_{j\chi},N']\subseteq\fg_{(j-1)\chi}$. Thus the first term lies in $[\fh,\mathfrak r_k]\subseteq\mathfrak r_k$ if $j=1$, and in $\mathfrak r_{k-j+1}$ by the inductive hypothesis if $j\geq2$. In the second term, $[\fg_{j\chi},\mathfrak r_k]$ lies in $\mathfrak r_{k-j}$ if $j<k$, and in $\fh$ if $j=k$. Hence this term lies in $[N',\mathfrak r_{k-j}]=\mathfrak r_{k-j+1}$ or in $[N',\fh]\subseteq\mathfrak r_1$, which completes the induction.

\smallskip
Next we apply Lemma \ref{lem:dual-filtration} to the adjoint representation of $L$ on $\fg$, with trace form $K_{\fg}|_L$, and to the subalgebra $\fq$. Let $\mathfrak u=\fq^\perp$. Since $(\fh\oplus L^+)^\perp=L^+$, we have $\mathfrak u=L^+\cap\mathfrak r^\perp\subseteq\fq$, and
\[
\mathfrak u\cap\fg_\chi=N,
\]
because $N$ is the annihilator of $\mathfrak r_1=N'$ in $\fg_\chi$. The lower central series of $\mathfrak u$ satisfies $C^m\subseteq\bigoplus_{k\geq m}\fg_{k\chi}$, so $\mathfrak u$ is nilpotent. Let $\mathcal F^\bullet$ be the resulting filtration of $L$. Since $\fq$ is the sum of its intersections with the components $\fg_{k\chi}$, so is each $\mathcal F^m$. Moreover, $\fh\oplus\fg_\chi\subseteq\fq=\mathcal F^0$ and $\mathcal F^2=[\mathfrak u,\mathfrak u]\subseteq\bigoplus_{k\geq2}\fg_{k\chi}$. Therefore
\begin{align}\label{eq:root-modules-filtration}
\mathcal F^1\cap\fh&=0, & \mathcal F^0\cap\fg_\chi&=\fg_\chi, & \mathcal F^1\cap\fg_\chi&=N, & \mathcal F^2\cap\fg_\chi&=0.
\end{align}

\smallskip
Next we construct a suitable specialization. For each $k\geq1$, choose a splitting of the finite filtration $\mathcal F^\bullet\cap\fg_{k\chi}$ in $\Verp$, and take the corresponding dual splitting of $\fg_{-k\chi}$ via $K_{\fg}$:
\begin{align*}
\fg_{k\chi}&=\bigoplus_{c}X_{k,c}, & \mathcal F^m\cap\fg_{k\chi}&=\bigoplus_{c\geq m}X_{k,c}; &
\fg_{-k\chi}&=\bigoplus_{c}X_{k,c}^*, & \mathcal F^m\cap\fg_{-k\chi}&=\bigoplus_{c\leq-m}X_{k,c}^*.
\end{align*}
The last equality holds because $(\mathcal F^{1-m})^\perp=\mathcal F^m$. Write $X_{-k,-c}=X_{k,c}^*$ and $X_{0,0}=\fh$, so that
\begin{align*}
L&=\bigoplus_{k,c}X_{k,c}, & \mathcal F^m&=\bigoplus_{k}\bigoplus_{c\geq m}X_{k,c}.
\end{align*}
By \eqref{eq:root-modules-filtration}, $X_{1,1}=N$ and $X_{1,0}$ is a complement of $N$ in $\fg_\chi$; both are non-zero.

For $s\neq0$, define $F_s\colon L\to L$ to multiply $X_{k,c}$ by $s^{-c}$. These rescalings fix $\fh$ and preserve each $\fg_{k\chi}$. They preserve $K_{\fg}|_L$, since opposite summands are scaled by inverse factors. By Lemma \ref{lem:dual-filtration}, a non-zero component $X_{k,c}\otimes X_{k',c'}\to X_{k+k',c''}$ of the bracket has $c''\geq c+c'$, and it is multiplied by $s^{c''-c-c'}$. Thus the transported bracket is polynomial in $s$, and in the specialization $L_0$,
\begin{equation}\label{eq:root-modules-bigrading}
[X_{k,c},X_{k',c'}]_0\subseteq X_{k+k',c+c'}.
\end{equation}

\smallskip
Finally we obtain an action of a two-dimensional torus. Define
\[
 \begin{aligned}
 \theta\colon T_0=\mathbb G_m^2&\longrightarrow\Aut_{\Verp}(L_0),\\
 (a,b)&\longmapsto\bigoplus_{k,c}a^kb^c\id_{X_{k,c}}.
 \end{aligned}
\]
By \eqref{eq:root-modules-bigrading}, $\theta$ acts by Lie algebra automorphisms, and it fixes $\fh=X_{0,0}$ pointwise. The kernel of $\theta$ is trivial: if $(a,b)\in T_0(R)$ acts trivially on $R\otimes L_0$ for a commutative algebra $R$, then $(a-1)\id_{R\otimes X_{1,0}}=0$ and $(ab-1)\id_{R\otimes N}=0$, so $a=b=1$ because $X_{1,0},N\neq0$. Hence $\theta$ is a closed immersion, that is, the action is faithful. It also preserves $[p]_0$: it fixes $\ft$, scales the other ordinary summands on which $[p]_0=0$, and preserves the bracket in the Jacobson formula. Now Lemma \ref{lem:root-contraction} \ref{it:root-contraction-bound} gives
\[
 2=\dim T_0\leq\dim_\Bbbk\operatorname{span}\{d\xi:\xi\in\Sigma\}=1.
\]
Hence we get a contradiction, which proves that $\fg_\chi$ is simple.

\smallskip
Thus every character component $\fg_\chi\ne 0$ is simple for $\chi\ne 0_Q$. The zero component is $\fg_{0_Q}=\fh$ by
Theorem \ref{thm:lattice} \ref{it:lattice-zero}, and by Theorem \ref{thm:structure}, $\fh=\ft\oplus\bigoplus_i\fs_i$. Here $\ft$ is a sum of trivial $\fh$-modules and each $\fs_i$ is simple under the adjoint action. Hence $\fg|_\fh$ is semisimple.

Finally, Lemma \ref{lem:character-differentials} \ref{it:character-differential-weights} expresses $\fg_\alpha$ as the sum of the character components with $d\chi=\alpha$. If $\alpha\neq0$, all those characters are non-zero, so all those components are simple.
\end{proof}

\section{Contragredient recognition}\label{sec:recognition}

Fix again $\fg$ strongly semisimple, $\fh$ a split Cartan subalgebra, and let $Q=X^*(T)$ be the character lattice of its algebraic torus $T$.

\subsection{Triangular decomposition and filtrations}
To give a contragredient presentation of $\fg$ over $\fh$, we first separate the non-zero characters into positive and negative ones. Choose a real linear form $\ell\colon Q\otimes_{\mathbb Z}\mathbb R\to\mathbb R$ such that $\ell(\chi)\neq0$ for every non-zero character $\chi$ such that $\fg_{\chi}\ne 0$. Such a choice exists because only finitely many characters occur, so we need only avoid finitely many proper hyperplanes in the dual space. Set
\begin{align*}
\fn^\pm &= \bigoplus_{\pm\ell(\chi)>0}\fg_\chi, &
\fb^\pm &= \fh\oplus\fn^\pm.
\end{align*}

\begin{lemma}\label{lem:triangular-decomposition}
\begin{enumerate}[leftmargin=*,label=\rm{(\roman*)}]
\item\label{item:triangular-decomposition} $\fg=\fn^-\oplus\fh\oplus\fn^+$ is a triangular decomposition. 

\item\label{item:npm-nilpotent} The subobjects $\fn^\pm$ are nilpotent Lie subalgebras normalized by $\fh$.

\item\label{item:Killing-perfect-pairing} The restriction $K_{\fg}\colon\fn^+\otimes\fn^-\to\one$ is a perfect pairing.
\end{enumerate}
\end{lemma}

\begin{proof}
\ref{item:triangular-decomposition} Every non-zero character occurring in $\fg$ belongs either to $\fn^-$ or $\fn^+$, while $\fg_{0_Q}=\fh$ by Theorem \ref{thm:lattice} \ref{it:lattice-zero}. Hence the direct sum follows. 

\smallbreak
\noindent\ref{item:npm-nilpotent} Since brackets add characters by Lemma \ref{lem:character-differentials} \ref{it:character-grading}, the subobjects $\fn^\pm$ are Lie subalgebras normalized by $\fh$. If $\fn^+=0$, then $\fn^-=0$ by the opposite character
pairings, so nilpotence is immediate. Otherwise, let $\alpha$ and $\omega$ be the smallest and largest positive values of $\ell$ on the characters occurring in $\fg$. A bracket of length $n$ in $\fn^+$ has character components with $\ell$-value at least $n\alpha$, so it vanishes when $n\alpha>\omega$. Thus $\fn^+$ is nilpotent; replacing $\ell$ by $-\ell$ proves the same for $\fn^-$.

\smallbreak
\noindent\ref{item:Killing-perfect-pairing} Opposite characters have opposite signs under $\ell$, so the asserted pairing between $\fn^+$ and $\fn^-$ is the combination of the perfect pairings of Theorem \ref{thm:lattice} \ref{it:lattice-pairing}.
\end{proof}


For this triangular decomposition, define the \emph{primitive subobjects} by
\begin{align*}
P^+&=\fn^+\cap[\fn^-,\fn^-]^\perp, & P^-&=\fn^-\cap[\fn^+,\fn^+]^\perp,
\end{align*}
with $\perp$ corresponding to $K_{\fg}$. We will prove in Theorem \ref{thm:primitive-pairing} that $P^\pm$ generate $\fn^\pm$ and that the restriction of $K_{\fg}$ is a perfect pairing, giving the data for our contragredient presentation. The proof compares the two lower central series and uses their heights as scaling exponents. We first show that such exponents must be additive whenever the transported bracket extends polynomially to zero. 

\begin{lemma}\label{lem:scalar-contraction}
Let $\Sigma=\{0_Q\}\cup\{\chi\in Q\colon\fg_\chi\neq0\}$, and let $w\colon\Sigma\to\mathbb Z$ be a function satisfying $w(-\chi)=-w(\chi)$. For $s\in\Bbbk^\times$, define $F_s\colon\fg\to\fg$ to act by $s^{w(\chi)}$ on each $\fg_\chi$ for $\chi\in\Sigma$.
If the transported bracket $[-,-]_s=F_s^{-1}\circ[-,-]\circ(F_s\otimes F_s)\colon \fg \otimes \fg \to \fg$ extends polynomially to $s=0$, then $w$ extends uniquely to a homomorphism $Q\to\mathbb Z$.
\end{lemma}
\begin{proof}
The condition on $w$ forces $w(0_Q)=0$, so $F_s$ fixes $\fh$. The opposite exponents also make $F_s$ preserve $K_{\fg}$, by Theorem \ref{thm:lattice} \ref{it:lattice-pairing}. By \S \ref{sec:contractions}, the specialization $\fg^{(0)}=(\fg,[-,-]_0)$ is a Lie algebra in $\Verp$. The Killing form of $(\fg,[-,-]_s)$ is $K_{\fg}$ for $s\neq0$, and polynomiality in the bracket gives the same Killing form at $s=0$.

For $\fg^{(0)}$, we have $[\fg_\chi, \fg_\psi]_0\neq 0$ only if $w(\chi+\psi)=w(\chi)+w(\psi)$. Let
\[
\Lambda=\langle(\chi,w(\chi)):\chi\in\Sigma\rangle_{\mathbb Z}
\subseteq Q\oplus\mathbb Z
\]
be the subgroup generated by these pairs. Since $Q\oplus\mathbb Z$ is finitely generated and free abelian, so is $\Lambda$; thus it is a lattice. The bracket condition above gives $\fg^{(0)}$ a $\Lambda$-grading, with $\fg_\chi$ in degree $(\chi,w(\chi))$.
The associated torus acts faithfully and fixes $\fh$. By Lemma \ref{lem:restricted}, its infinitesimal action consists of inner derivations $\ad(x)$; since these vanish on $\fh$, we have $x\in C_{\fg^{(0)}_{\mathrm{cl}}}(\fh)$.
On each bracket map $\fh\otimes\fg_\chi\to\fg_\chi$, the input and output scalings cancel, so specialization leaves the adjoint $\fh$-action unchanged. Hence Theorem \ref{thm:structure} identifies this centralizer with $\ft$, and the differential of the torus action embeds into $\ad\ft$. Injectivity of $\ad$ from Lemma \ref{lem:restricted} and
Theorem \ref{thm:lattice} \ref{it:lattice-support} now give
\[
\operatorname{rank}\Lambda\leq\dim(\ad\ft) = \dim\ft=\operatorname{rank}Q.
\]
The projection $\Lambda\to Q$ is surjective by Theorem \ref{thm:lattice} \ref{it:lattice-support}. Its kernel is therefore a rank-zero subgroup of $\mathbb Z$, hence zero. Thus $\Lambda$ is the graph of a homomorphism extending $w$, which is unique because $\Sigma$ generates $Q$.
\end{proof}

We next compare the bracket of $\fn^-$ with the lower central series of $\fn^+$.
By Lemma~\ref{lem:triangular-decomposition}\ref{item:Killing-perfect-pairing},
$K_\fg$ restricts to a perfect pairing $\fn^+\otimes\fn^-\to\one$. It induces a
perfect pairing
\begin{equation}\label{eq:filtered-transpose-pairing}
\langle-,-\rangle\colon
(\fn^+\otimes\fn^+)\otimes(\fn^-\otimes\fn^-)
\xrightarrow{\id\otimes c\otimes\id}
(\fn^+\otimes\fn^-)\otimes(\fn^+\otimes\fn^-)
\xrightarrow{K_\fg\otimes K_\fg}\one ,
\end{equation}
given schematically by
$\langle x\otimes y,\,u\otimes v\rangle=K_\fg(x,u)\,K_\fg(y,v)$.

The \emph{transpose} of the bracket of $\fn^-$ is the unique morphism
$\delta\colon\fn^+\to\fn^+\otimes\fn^+$ such that, schematically,
\[
\langle\delta(x),\,u\otimes v\rangle=K_\fg\bigl(x,[u,v]\bigr)
\qquad(x\in\fn^+,\ u,v\in\fn^-).
\]
Equivalently, $\delta$ is the composite
$\fn^+\cong(\fn^-)^*\to(\fn^-\otimes\fn^-)^*\cong\fn^+\otimes\fn^+$. Here the
middle arrow is the dual of the bracket, and the outer isomorphisms are induced by
$K_\fg$ and by \eqref{eq:filtered-transpose-pairing}. Thus $\delta$ encodes the
bracket of $\fn^-$ as a morphism defined on $\fn^+$.

Let $C^\bullet$ be the lower central series of $\fn^+$, and $F^\bullet$ the
induced filtration on $\fn^+\otimes\fn^+$:
\[
C^1=\fn^+,\qquad C^{m+1}=[\fn^+,C^m],\qquad
F^m=\sum_{i+j\geq m}C^i\otimes C^j.
\]
The next lemma says that $\delta$ is compatible with these filtrations.
Dually, the bracket of $\fn^-$ respects the filtration of $\fn^-$ by the
annihilators of the $C^m$.

\begin{lemma}\label{lem:filtered-transpose}
The transpose $\delta$ preserves these filtrations: $\delta(C^m)\subseteq F^m$ for all $m\geq1$.
\end{lemma}
\begin{proof}
We prove this using orthogonal complements with respect to $K_{\fg}$ in $\fg$. By Theorem \ref{thm:lattice} \ref{it:lattice-pairing} and Lemma \ref{lem:triangular-decomposition}, we have $(\fn^+)^\perp=\fh\oplus\fn^+=\fb^+$. Thus $\fb^+$ is a subalgebra containing $(\fb^+)^\perp=\fn^+$, which is nilpotent, and Lemma \ref{lem:dual-filtration} applies to the adjoint representation of $\fg$, with trace form $K_{\fg}$, and to $\fq=\fb^+$. For each $r\geq0$ we set $E_r\coloneqq(C^{r+1})^\perp\subseteq\fg$. In the notation of that lemma, $E_r=\mathcal F^{-r}$, so
\[
[E_i,E_j]\subseteq E_{i+j}\qquad(i,j\geq0).
\]

\smallskip
Now we prove that the bracket on $\fn^-$ preserves its dual filtration. Set
\[
D_r=E_r\cap\fn^-=\fn^-\cap(C^{r+1})^\perp\qquad(r\geq0).
\]
Since $\fn^-$ is a Lie subalgebra, the previous inclusion gives
\[
[D_i,D_j]\subseteq\fn^-\cap E_{i+j}=D_{i+j}.
\]

\smallskip
Finally we prove that $\delta(C^m)\subseteq F^m$. Let $(F^m)^\perp$ denote the annihilator of $F^m$ in $\fn^-\otimes\fn^-$ with
respect to the pairing \eqref{eq:filtered-transpose-pairing}.
Choose a splitting of the finite filtration $C^\bullet$ in $\Verp$, and take the corresponding dual splitting of $\fn^-$ via $K_{\fg}$:
\begin{align*}
\fn^+&=\bigoplus_{r\geq1}X_r, & C^i&=\bigoplus_{r\geq i}X_r; & \fn^-&=\bigoplus_{r\geq1}X_r^*, & D_i&=\bigoplus_{1\leq r\leq i}X_r^*.
\end{align*}
Consequently, the tensor filtration and its annihilator are
\[
F^m=\bigoplus_{r+s\geq m}X_r\otimes X_s,
\qquad (F^m)^\perp=\bigoplus_{r+s<m}X_r^*\otimes X_s^* 
= \sum_{i+j<m}D_i\otimes D_j.
\]
If $i+j<m$, we have that $[D_i,D_j]\subseteq D_{i+j}$ annihilates $C^m\subseteq C^{i+j+1}$. By definition, $\delta(C^m)$ therefore annihilates $(F^m)^\perp$. As the pairing \eqref{eq:filtered-transpose-pairing} is perfect, $\delta(C^m)\subseteq F^m$, as required.
\end{proof}

\subsection{Primitive generators}
In order to give a presentation as a contragredient Lie algebra for each strongly semisimple Lie algebra $\fg$, we  identify generators for $\fn^+$ and $\fn^-$. Set 
\begin{align}\label{eq:strogly-ss-roots}
\varDelta^{\pm} &\coloneqq \{\chi: \fg_{\chi}\ne0,\, \pm \ell(\chi)>0\},&  \text{so }\fn^{\pm}&=\oplus_{\chi\in\varDelta^{\pm}} \fg_{\chi},
\end{align}

\begin{theorem}\label{thm:primitive-pairing}
The subobjects $P^\pm$ generate $\fn^\pm$ as Lie algebras, and $K_{\fg}\colon P^+\otimes P^-\to\one$ is a perfect pairing. There is a homomorphism $\operatorname{ht}\colon Q\to\mathbb Z$, positive on the characters occurring in $\fn^+$, such that the grading
\[
\fg_{[m]}=\bigoplus_{\operatorname{ht}(\chi)=m}\fg_\chi
\]
satisfies $\fg_{[0]}=\fh$ and $\fg_{[\pm1]}=P^\pm$.
\end{theorem}
\begin{proof}
If $\fn^+=0$, then $\fn^-=0$ by Lemma \ref{lem:triangular-decomposition} \ref{item:Killing-perfect-pairing}, and the assertions hold with $\operatorname{ht}=0$. Otherwise, $\varDelta^{\pm}\ne \emptyset$. Write $C^m(\fn^\pm)$ for the two lower central series. Each term is character-graded and $\fh$-stable. By Theorem~\ref{thm:root-modules}, each is therefore a direct
sum of whole character components. For each $\chi\in\varDelta^+$ we define their \emph{heights} by
\[
h_\pm(\chi)=\max\{m\geq1:\fg_{\pm\chi}\subseteq C^m(\fn^\pm)\}.
\]
Nilpotence makes these well-defined positive integers.

\smallskip
First we show that the components of height one generate $\fn^\pm$. Let $G_\pm\subseteq\fn^\pm$ be the Lie subalgebra generated by $\bigoplus_{\chi\in I_\pm}\fg_{\pm\chi}$, where $I_\pm=\{\chi\in\varDelta^+\colon h_\pm(\chi)=1\}$. We prove that $\fg_{\pm\chi}\subseteq G_\pm$ for every $\chi\in\varDelta^+$, by induction on the value $\ell(\chi)>0$.

If $\ell(\chi)$ is minimal, then $h_\pm(\chi)=1$ and $\fg_{\pm\chi}$ is one of the generators. Indeed, $C^2(\fn^\pm)=[\fn^\pm,\fn^\pm]$, and the bracket $\fn^\pm\otimes\fn^\pm\to\fn^\pm$ is the sum of its components $\fg_{\pm\alpha}\otimes\fg_{\pm\beta}\to\fg_{\pm(\alpha+\beta)}$ with $\alpha,\beta\in\varDelta^+$, by Lemma~\ref{lem:character-differentials} \ref{it:character-grading}. For each pair with $\alpha+\beta=\chi$, we have $\ell(\alpha),\ell(\beta)>0$ and $\ell(\alpha)+\ell(\beta)=\ell(\chi)$, so $\ell(\alpha),\ell(\beta)<\ell(\chi)$. Thus $\fg_{\pm\chi}\not\subseteq C^2(\fn^\pm)$ by the minimality.

Now assume that $\ell(\chi)$ is not minimal, and $\fg_{\pm\chi'}\subseteq G_\pm$ for every $\chi'\in\varDelta^+$ such that $\ell(\chi')<\ell(\chi)$. If $h_\pm(\chi)=1$, then $\fg_{\pm\chi}$ is again one of the generators. Otherwise $\fg_{\pm\chi}\subseteq C^2(\fn^\pm)$, and $\fg_{\pm\chi}$ is the sum of the images of the components with $\alpha+\beta=\chi$. For each such pair, $\ell(\alpha),\ell(\beta)<\ell(\chi)$. By induction, $\fg_{\pm\alpha},\fg_{\pm\beta}\subseteq G_\pm$, and hence $\fg_{\pm\chi}\subseteq G_\pm$. Therefore $G_\pm=\fn^\pm$.


\smallskip
Next we show that each height function $h_{\pm}$ extends to a homomorphism $Q\to\mathbb Z$. Set $w(0_Q)=0$, $w(\chi)=-h_+(\chi)$ and $w(-\chi)=h_+(\chi)$ for $\chi\in\varDelta^+$. To apply Lemma \ref{lem:scalar-contraction}, we have to check that the exponent $w(\eta)+w(\theta)-w(\eta+\theta)$ of every non-zero transported bracket is nonnegative; see \S \ref{sec:contractions}.
\begin{itemize}[leftmargin=*]
\item If $\chi,\psi \in \varDelta^+$, a non-zero bracket $\fg_\chi\otimes\fg_\psi\to\fg_{\chi+\psi}$ is $\fh$-equivariant, hence an epimorphism by Theorem \ref{thm:root-modules}.
Since $[C^i(\fn^+),C^j(\fn^+)]\subseteq C^{i+j}(\fn^+)$, its exponent satisfies
\[
w(\chi)+w(\psi)-w(\chi+\psi) = h_+(\chi+\psi)-h_+(\chi)-h_+(\psi)\geq0.
\]
\item For $\chi,\psi\in\varDelta^+$, the transpose of a non-zero bracket $\fg_{-\chi}\otimes\fg_{-\psi}\to\fg_{-(\chi+\psi)}$ is a non-zero component of $\delta|_{\fg_{\chi+\psi}}$ with target $\fg_\chi\otimes\fg_\psi$.
By Lemma \ref{lem:filtered-transpose}, this requires $h_+(\chi+\psi)\leq h_+(\chi)+h_+(\psi)$, so
\[
w(-\chi)+w(-\psi)-w(-\chi-\psi) = h_+(\chi)+h_+(\psi)-h_+(\chi+\psi)\geq0.
\]
\item For a remaining non-zero bracket $\fg_\eta\otimes\fg_\theta\to\fg_{\eta+\theta}$,
put $\kappa=-\eta-\theta$. Then 
\[
\fg_\eta\otimes\fg_\theta\otimes\fg_\kappa \xrightarrow{[-,-]\otimes\id}
\fg_{\eta+\theta}\otimes\fg_\kappa  \xrightarrow{K_{\fg}}\one,
\]
is non-zero because $K_{\fg}$ pairs $\fg_{\eta+\theta}$ perfectly with $\fg_\kappa$. On the same domain, invariance gives
\[
K_{\fg}\circ([-,-]\otimes\id)=K_{\fg}\circ(\id\otimes[-,-]).
\]
The two bracket components in this equation contribute the same exponent, since
\[
w(\eta)+w(\theta)-w(\eta+\theta)=w(\eta)+w(\theta)+w(\kappa)
=w(\theta)+w(\kappa)-w(\theta+\kappa).
\]
Together with symmetry of $K_{\fg}$, this lets us cyclically permute the three factors. If all three characters are non-zero, we can therefore bracket two of the same sign, whose exponent is nonnegative by the preceding checks. If one is zero, the others are opposite and the exponent is zero. Thus the transported bracket is polynomial. 
\end{itemize}
By Lemma \ref{lem:scalar-contraction}, $w$ extends to a homomorphism, whose negative extends $h_+$. Interchanging $\fn^+$ and $\fn^-$ gives a homomorphism taking $-\chi$ to $h_-(\chi)$; its negative extends $h_-$.

\smallskip
Using the previous statements, we now show that the height functions $h_+$ and $h_-$ agree. Indeed, every $\chi\in\varDelta^+$ is the character of a non-zero iterated bracket of components with characters $\chi_1,\ldots,\chi_m\in I_+$ such that $\chi=\chi_1+\cdots+\chi_m$, so
\[
h_-(\chi)=\sum_{j=1}^m h_-(\chi_j) \geq m=\sum_{j=1}^m h_+(\chi_j)=h_+(\chi).
\]
Using the generators indexed by $I_-$ gives the reverse inequality. The two extensions therefore agree on the character support, hence on $Q$ by Theorem \ref{thm:lattice} \ref{it:lattice-support}. Denote their common homomorphism by $\operatorname{ht}$ and put $I=I_+=I_-$.

\smallskip
Finally we show that \[
P^\pm=\bigoplus_{\chi\in I}\fg_{\pm\chi}=\fg_{[\pm1]},
\qquad \fg_{[0]}=\fh .
\]
Thus, $P^\pm$ generates $\fn^\pm$, and $K_\fg\colon P^+\otimes P^-\to\one$ is a perfect pairing. 

Recall that $P^{\pm}=\fn^{\pm}\cap C^2(\fn^{\mp})^\perp$. Since each $C^2(\fn^\mp)$ is a sum of whole character components, it is the sum of the components of height at least two:
\[
C^2(\fn^\mp)=\bigoplus_{\chi\in\varDelta^+\setminus I}\fg_{\mp\chi}.
\]
By Theorem~\ref{thm:lattice} \ref{it:lattice-pairing}, $K_\fg$ pairs $\fg_\chi$ perfectly with $\fg_{-\chi}$ and vanishes on $\fg_\chi\otimes\fg_{-\psi}$ for $\chi\neq\psi$. Hence the pairing between $\fn^\pm=\bigoplus_{\chi\in\varDelta^+}\fg_{\pm\chi}$ and $C^2(\fn^\mp)$ is the direct sum of these perfect pairings over $\chi\in\varDelta^+\setminus I$, whose kernel on the side of $\fn^\pm$ is the sum of the remaining components; namely, $P^\pm=\bigoplus_{\chi\in I}\fg_{\pm\chi}$.

The pairing $K_\fg\colon P^+\otimes P^-\to\one$ is the direct sum of the perfect pairings $\fg_\chi\otimes\fg_{-\chi}\to\one$ with $\chi\in I$, hence it is perfect. We have $\operatorname{ht}=h_+\geq1$ on $\varDelta^+$, and hence $\operatorname{ht}\leq-1$ on $-\varDelta^+$. 
Thus no non-zero character occurring in $\fg$ has height zero, and $\fg_{[0]}=\fg_{0_Q}=\fh$ by Theorem~\ref{thm:lattice} \ref{it:lattice-zero}. Likewise, the characters occurring in $\fg$ with height
$\pm1$ are exactly the $\pm\chi$ with $\chi\in I$, so
$\fg_{[\pm1]}=\bigoplus_{\chi\in I}\fg_{\pm\chi}=P^\pm$.
\end{proof}

\subsection{The contragredient presentation}
We use the notation of \cite{ACEOPS}*{\S7.1}. For a reduced contragredient datum $(\rho,\mathtt d)$ over $\fh$, where $\fh$ has enough modules, $\widetilde\fg(\rho,\mathtt d)$ denotes the auxiliary algebra, $\mathtt m$ its unique maximal $\mathbb Z$-homogeneous ideal meeting $\fh$ trivially, and $\fg(\rho,\mathtt d)=\widetilde\fg(\rho,\mathtt d)/\mathtt m$ the contragredient Lie algebra. For a symmetrizable datum $(\rho,\mathtt K)$, satisfying \textup{(SD1)}--\textup{(SD2)} of \cite{ACEOPS}*{\S7.1},  $(\rho,\mathtt d_{\rho,\mathtt K})$ is the associated reduced datum.

\begin{theorem}\label{thm:recognition}
Identify $P^-$ with $(P^+)^*$ using $K_{\fg}$, and denote the bracket maps by
\begin{align*}
&\rho\colon\fh\otimes P^+\xrightarrow{[-,-]}P^+,
&
&\mathtt d\colon P^+\otimes P^-\xrightarrow{[-,-]}\fh.
\end{align*}
Then $(\rho,K_{\fg}|_\fh)$ is a symmetrizable contragredient datum over $\fh$, with associated reduced datum $(\rho,\mathtt d)$.
The inclusions of $P^-,\fh,P^+$ into $\fg$ induce an isomorphism of $\mathbb Z$-graded Lie algebras
\[
\fg(\rho,\mathtt d)\xrightarrow{\sim}\fg,
\]
where $\fg$ carries the height grading of Theorem \ref{thm:primitive-pairing}.
\end{theorem}

\begin{proof}
First we show that the pair $(\rho,K_{\fg}|_\fh)$ is symmetrizable, with associated reduced datum $(\rho,\mathtt d)$.
We check the two conditions of \cite{APS}*{Definition 4.42}.
\begin{enumerate}[label=(SD\arabic*),leftmargin=*]
\item By Theorem~\ref{thm:root-modules}, $P^+$ is a finite direct sum of simple $\fh$-modules $\fg_\chi$, on which $\ft$ acts by $d\chi\neq0$. Hence (SD1) holds by \cite{ACEOPS}*{Remark 7.3}. Choose $t\in\ft$ outside their finitely many kernels; then $\ad t$ is invertible on $P^+$. For every simple subobject $j\colon S\hookrightarrow P^+$ and simple quotient $\pi\colon P^+\twoheadrightarrow U$ in $\Verp$, this gives $\rho\circ(\id_\fh\otimes j)\neq0$ and $\pi\circ\rho\neq0$, since their restrictions along $t$ are $(\ad t)\circ j$ and $\pi\circ\ad t$, respectively.
\item The form $K_{\fg}|_\fh$ is symmetric and invariant, and is non-degenerate by Theorem \ref{thm:structure}.
\end{enumerate}
Thus $(\rho,K_{\fg}|_\fh)$ is a symmetrizable contragredient datum.

It remains to identify its associated map with $\mathtt d$. By Theorem \ref{thm:primitive-pairing}, $K_{\fg}$ identifies $P^-$ with $(P^+)^*$ as $\fh$-modules, and the height grading gives $[P^+,P^-]\subseteq\fh$. Invariance gives
\[
K_{\fg}|_\fh\circ(\id_\fh\otimes\mathtt d) =K_{\fg}|_{P^+\otimes P^-}\circ(\rho\otimes\id_{P^-})
\colon\fh\otimes P^+\otimes P^-\to\one.
\]
This is the identity characterizing the associated map in \cite{APS}*{Lemma 4.45}. Hence $(\rho,\mathtt d)$ is the associated reduced datum by \cite{APS}*{Lemma 4.47}. 

\smallskip
Next we show that the inclusions of $P^-,\fh,P^+$ make $\fg$ a graded quotient of the auxiliary algebra. 
The adjoint $\fh$-module $\fg$ is faithful: any subobject of $\fh$ acting trivially on $\fg$ is $K_{\fg}$-orthogonal to $\fg$, hence zero. Thus every simple subobject of $\fh$ acts nontrivially on this module, so $\fh$ has enough modules in the sense of
\cite{APS}*{Definition 4.13}.

The inclusions satisfy the defining relations of the auxiliary algebra and therefore induce
\[
\Phi\colon\widetilde{\fg}(\rho,\mathtt d)\longrightarrow\fg.
\]
By Theorem \ref{thm:primitive-pairing}, $\Phi$ is surjective and maps the degree-$m$ component of $\widetilde{\fg}(\rho,\mathtt d)$ into $\fg_{[m]}$.
Since $\Phi$ is graded, its kernel is homogeneous.  Moreover,
$\ker\Phi\cap\fh=0$ because $\Phi$ restricts to the identity on $\fh$.

\smallskip
Finally we prove that $\ker\Phi=\mathtt m$, which implies the existence of the desired isomorphism. 
For every $m\in\mathbb Z$, the pairing $K_{\fg}\colon\fg_{[m]}\otimes\fg_{[-m]}\to\one$ is perfect: it is the direct sum of the perfect pairings between opposite character components from Theorem \ref{thm:lattice} \ref{it:lattice-pairing}.
Since $K_{\fg}$ is symmetric and invariant, the recognition criterion \cite{APS}*{Proposition 4.39} applies to the quotient above, giving $\ker\Phi=\mathtt m$. Thus $\Phi$ descends to the stated graded isomorphism.
\end{proof}

Now we describe $\varDelta^{\pm}$ from \eqref{eq:strogly-ss-roots}, which is associated with the root system of contragredient Lie algebras introduced in \cite{ACEOPS}. Set
\begin{align*}
 \varPi=\{\chi\in \varDelta^+ | \fg_{\chi} \subseteq P^+\}.
\end{align*}

\begin{corollary}\label{cor:simple-character-basis}
The set $\varPi$ is a $\mathbb Z$-basis of $Q$, and
$\varDelta^\pm\subseteq\pm\mathbb Z_{\geq0}\varPi$.
\end{corollary}

\begin{proof}
Write $P^+=\bigoplus_{i=1}^r\fg_{\chi_i}$, and set $\Lambda=\bigoplus_{i=1}^r\mathbb Z \alpha_i$.
These summands are $\fh$-submodules by Theorem \ref{thm:lattice} \ref{it:lattice-modules}. Thus \cite{APS}*{Theorem 4.50} gives the contragredient algebra a $\Lambda$-grading, which the isomorphism of Theorem \ref{thm:recognition} transfers to $\fg$, with
\begin{align*}
\deg\fh&=0, & \deg\fg_{\chi_i}&=\alpha_i, & \deg\fg_{-\chi_i}&=-\alpha_i, & 1\le i\le r.
\end{align*}
The corresponding torus $T'\simeq\mathbb G_m^r$ acts faithfully already on $P^+$, so $T'\subseteq A^\circ$ and $X^*(T')=\Lambda$.

Define $\Lambda\to Q$ by $\alpha_i\mapsto\chi_i$. As $\fg$ is generated by $\fh$, $P^+$ and $P^-$, see Theorem \ref{thm:primitive-pairing}, every supported character is an integral linear combination of the $\chi_i$. Since the support generates $Q$ by Theorem \ref{thm:lattice} \ref{it:lattice-support}, the map $\Lambda\to Q$ is surjective and thus induces a closed immersion $T\to T'$.
The induced action agrees with the original $T$-action on the generators, hence on $\fg$. Maximality of $T$ from Theorem \ref{thm:integration} therefore gives $T=T'$, so $\Lambda\xrightarrow{\sim}Q$ and the $\chi_i$ form a basis.
Finally, \cite{APS}*{Theorem 4.50} places $\fn^+$ and $\fn^-$ in the nonnegative and nonpositive cones of $\Lambda$, respectively, which proves the assertions about coordinates.
\end{proof}

\subsection{Strong semisimplicity of contragredient Lie algebras}

In Theorem \ref{thm:recognition}, we proved that every strongly semisimple Lie algebra is the contragredient Lie algebra of a symmetrizable datum over any of its split Cartan subalgebras.
In this subsection we go in the opposite direction. We determine when the contragredient Lie algebra of a reduced datum is strongly semisimple, and we identify the data whose base is then a split Cartan subalgebra.

We first prove that strong semisimplicity can be tested on the degree-zero component.

\begin{theorem}\label{thm:cartan-type-criterion}
Let $(\rho,\mathtt d)$ be a reduced contragredient datum
over $\fh$ with enough modules, and assume that
$\fg=\fg(\rho,\mathtt d)$ has finite length.
Then $\fg$ is a strongly semisimple Lie algebra in $\Verp$ if and only if
$K_\fg|_\fh$ is non-degenerate.

If these equivalent conditions hold and
$[\fh_{\mathrm{cl}},\fh]=0$, then $\fh$ is a split Cartan
subalgebra of $\fg$, and $\ttV$ is a semisimple $\fh$-module.
\end{theorem}

\begin{proof}
By \cite{APS}*{(4.32) and Theorem 4.33}, $\fg$ has a canonical $\mathbb Z$-grading 
\[
 \fg=\bigoplus_{n\in\mathbb Z}\fg_n,\qquad  \fg_0=\fh,\qquad \fg_1=\ttV,\qquad \fg_{-1}=\ttV^*.
\]
This defines an action of $\mathbb G_m$ by automorphisms
of $\fg$. Since automorphisms preserve the Killing form,
we obtain $ K_\fg(\fg_n,\fg_m)=0$ whenever $n+m\neq0$.
Thus $\fh=\fg_0$ is orthogonal to all non-zero degrees.
It follows that non-degeneracy of $K_\fg$ implies
non-degeneracy of $K_\fg|_\fh$.

Conversely, suppose that $K_\fg|_\fh$ is non-degenerate. Then the radical $\mathcal R$ of $K_\fg$ is a homogeneous ideal and satisfies $\mathcal R\cap\fh=0$.
Its inverse image in the auxiliary algebra
$\widetilde\fg(\rho,\mathtt d)$ is therefore a homogeneous
ideal meeting $\fh$ trivially.
By the defining maximality property of the contragredient quotient, this inverse image equals the defining ideal; see \cite{APS}*{Theorem 4.18(d) and Definition 4.30}.
Hence $\mathcal R=0$. 
Moreover, $\fg$ is a Lie algebra in $\Verp$ by Cartan's criterion \cite{ACEOPS}*{Theorem 4.10}.

\smallskip
Now assume that $\fg$ is strongly semisimple and that $[\fh_{\mathrm{cl}},\fh]=0$. Put $A=\Aut_{\Verp}(\fg)$, and let $S\subseteq A^\circ$ be the image of the grading action, so that $\fg^S=\fh$.
Choose a maximal torus $T\subseteq A^\circ$ containing $S$. By \Cref{cor:cartan-algebraic-tori} and
Theorem \ref{thm:lattice}~\ref{it:lattice-zero}, $\mathfrak c\coloneqq \fg^T$ is a split Cartan subalgebra.
Since $S\subseteq T$, we have $\mathfrak c\subseteq\fh$, and hence $\mathfrak c_{\mathrm{cl}}\subseteq\fh_{\mathrm{cl}}$. The centrality assumption gives
$\fh\subseteq C_\fg(\mathfrak c_{\mathrm{cl}})  =\mathfrak c$.
Thus $\fh=\mathfrak c$ is split Cartan.
Finally, by Theorem \ref{thm:root-modules}, the adjoint
$\fg$ is semisimple over $\fh$. Its submodule $\ttV=\fg_1$ is therefore semisimple as well.
\end{proof}

\begin{definition}\label{def:strongly-semisimple-datum}
A symmetrizable contragredient datum $(\rho,\mathtt K)$ over a Lie algebra $\fh$ with enough modules is
\emph{strongly semisimple} if its contragredient algebra
$\fg=\fg(\rho,\mathtt d_{\rho,\ttK})$ has finite length,
$K_\fg|_\fh$ is non-degenerate, and $\fh_{\mathrm{cl}}$ is
central in $\fh$.
\end{definition}

\begin{remark}\label{rem:ss-symmetrizable}
This definition makes sense for any reduced contragredient datum $(\rho,\mathtt d)$. However, if $\fg(\rho,\mathtt d)$ is strongly semisimple and $\ttK\coloneqq K_\fg|_\fh$,
then $(\rho,\ttK)$ is a symmetrizable datum, and $\mathtt d=\mathtt d_{\rho,\ttK}\circ(\id_{\ttV}\otimes\theta)$ for an automorphism $\theta$ of the $\fh$-module $\ttV^*$ dual to $\rho \colon \fh \otimes \ttV \to \ttV$.
In particular, $\fg(\rho,\mathtt d)\cong\fg(\rho,\mathtt d_{\rho,\ttK})$. Indeed, the grading makes $K_\fg$ a perfect pairing between $\fg_1=\ttV$ and $\fg_{-1}=\ttV^*$. Hence there is a unique $\fh$-module automorphism $\theta$ of $\ttV^*$ such that $K_\fg(v,f)=\operatorname{ev}(v,\theta f)$, with $\operatorname{ev}$ denoting the pairing in this order. Invariance gives, schematically,
\[
 \ttK(h,\mathtt d(v,f))=\operatorname{ev}(\rho(h,v),\theta f).
\]
If a simple subobject $S\subseteq\ttV$ were annihilated by $\fh$, this identity would give $\mathtt d(S,\ttV^*)=0$. If a simple quotient $\pi\colon\ttV\twoheadrightarrow U$ satisfied $\pi\rho=0$, it would give $\mathtt d(\ttV,\theta^{-1}(\pi^*U^*))=0$. Both contradict reducedness. This proves \textup{(SD1)}, and Theorem~\ref{thm:cartan-type-criterion} gives \textup{(SD2)}. The same identity now gives the formula for $\mathtt d$. Acting by $\theta$ on the negative generators and by the identity in degrees $0,1$ identifies the two presentations.
\end{remark}

Combining the criterion in Theorem \ref{thm:cartan-type-criterion} with the contragredient presentation of Theorem \ref{thm:recognition}, we obtain the following characterization.

\begin{theorem}\label{thm:cartan-type-classification}
A Lie algebra $\fg$ in $\Verp$ is strongly semisimple
if and only if it is isomorphic to the contragredient
algebra of a strongly semisimple datum over a split-Cartan subalgebra.
\end{theorem}

\begin{proof}
One implication is Theorem~\ref{thm:cartan-type-criterion}. Conversely, let $\fg$ be strongly semisimple and choose a split Cartan subalgebra $\fh$. By Theorem \ref{thm:recognition}, $\fg$ is isomorphic to the contragredient algebra of the symmetrizable datum $(\rho,K_\fg|_\fh)$. By Theorem \ref{thm:structure}, $K_\fg|_\fh$ is non-degenerate and $\fh_{\mathrm{cl}}$ is central in $\fh$. Thus this datum is strongly semisimple.
\end{proof}

\section{Examples and linear reductivity}\label{sec:restrictions}
Let $\fh$ be a split Cartan subalgebra of a strongly semisimple Lie algebra $\fg$. By Theorem~\ref{thm:structure}, $K_\fg$ restricts
non-degenerately to each invariantless simple factor $\fq$ of $\fh$. Recall that a Lie algebra is \emph{linearly reductive} if its category of finite modules is semisimple.

We give three examples in which $\fg$ is simple and is strongly semisimple, but the invariantless simple factor $\fq$ fails to be linearly reductive.
In the first example, $K_\fq$ is non-degenerate while the categorical
dimension of $\fq$ is zero. In the second, $K_\fq$ vanishes even
though $K_\fg$ restricts non-degenerately to $\fq$. The third example
shows that $\fq$ can have both non-zero categorical dimension and
non-degenerate Killing form and still fail to be linearly reductive.

\subsection{The orthogonal construction}
The goal of this section is to realize an orthogonal Lie algebra as the invariantless part of a split Cartan subalgebra.

Recall that the simple objects $L_1=\one,L_2,\ldots,L_{p-1}$ of $\Verp$ have categorical dimensions $\dim L_i=i\in\Bbbk$. The
odd-indexed ones are the simple objects of $\Verp^+$ and carry non-degenerate symmetric forms. Let $Y$ be a nonzero orthogonal direct sum of distinct odd-indexed objects. In this section, we compare $\fso(Y)$ with $\fso(Y\perp H)$, where
$H=\one u\oplus\one v$ is the hyperbolic plane, with
$\langle u,u\rangle=\langle v,v\rangle=0$ and
$\langle u,v\rangle=1$. In $Y\perp H$, both $u$ and $v$
are orthogonal to $Y$.

We first record the two traces that enter the calculation. For an object $Z$ equipped with a non-degenerate symmetric form, $\fso(Z)$ is the Lie algebra of skew-adjoint endomorphisms of $Z$, see \cite{Kan}*{\S 3.3} and \cite{N}*{\S 3.3}. Its natural module
gives the trace form $b_Z(x,y)=\tr_Z(xy)$, whereas its adjoint
module gives $K_{\fso(Z)}$. The trace pairing on $\End(Z)$ is
non-degenerate, and transpose is self-adjoint for this pairing.
Its two eigenspaces, the self-adjoint and skew-adjoint endomorphisms,
are therefore orthogonal. In particular, the restriction $b_Z$ to
$\fso(Z)$ is non-degenerate.

The symmetric form identifies $\fso(Z)$ with $\wedge^2 Z$. Writing
$d=\dim Z$, we have
\begin{equation}\label{eq:orthogonal-forms}
\dim\fso(Z)=\frac{d(d-1)}2,
\qquad K_{\fso(Z)}=(d-2)b_Z.
\end{equation}

The orthogonal Lie algebra of $H$ is spanned by
the endomorphism $t$ that sends $u$ to $u$ and $v$ to $-v$.
Extend $t$ by zero on $Y$ and set
\begin{equation}\label{eq:orthogonal-ambient}
\fq=\fso(Y),\qquad \fg=\fso(Y\perp H),\qquad
\fh=\Bbbk t\oplus\fq.
\end{equation}
Thus the two summands of $\fh$ act on the two orthogonal summands
$H$ and $Y$, respectively.

To see why $\fq$ is invariantless, write
$Y=Y_1\perp\cdots\perp Y_r$. Expanding $\wedge^2Y$ gives
\begin{equation}\label{eq:orthogonal-blocks}
\fq=\bigoplus_i\fso(Y_i)\oplus\bigoplus_{i<j}(Y_i\otimes Y_j).
\end{equation}
A map $\one\to\fso(Y_i)$ would give a skew-adjoint endomorphism
of the simple object $Y_i$. Every endomorphism of $Y_i$ is scalar,
and the only skew-adjoint scalar is zero. An off-diagonal block
also has no unit summand, since
$\Hom_{\Verp}(\one,Y_i\otimes Y_j)\simeq\Hom_{\Verp}(Y_i,Y_j)=0$
for $i\neq j$. Thus $\fh_{\mathrm{cl}}=\Bbbk t$.

The off-diagonal blocks also explain why $Y$ is simple as a
$\fq$-module. Any non-zero subobject of $Y$ is a sum of some of the
$Y_i$, since they are simple and pairwise nonisomorphic. If a
$\fq$-submodule contains $Y_i$, the block $Y_i\otimes Y_j$ maps
$(Y_i\otimes Y_j)\otimes Y_i$ onto $Y_j$ by contraction with the
form on $Y_i$. The submodule therefore contains every $Y_j$.

Now expand $\wedge^2(Y\perp H)$. The summands $\wedge^2Y=\fq$ and
$\wedge^2H=\Bbbk t$ have weight zero for $\ad(t)$. The two mixed
summands have weights $-1$ and $1$, respectively, giving
\begin{align}\label{eq:orthogonal-three-grading}
\fg&=Y_-\oplus\fh\oplus Y_+, &Y_-&=Y\wedge v\simeq Y, & Y_+&=u\wedge Y\simeq Y.
\end{align}
The zero weight space is exactly $\fh$, so $\fh$ is a split Cartan
subalgebra by Definition~\ref{def:split-cartan}. On each of $Y_-$
and $Y_+$, the factor $\fq$ acts by its natural action on $Y$.
In particular, both are simple $\fh$-modules.

We can see explicitly how the two copies of $Y$ generate $\fg$.
Identify $a\wedge b$ with the endomorphism
$w\mapsto\langle b,w\rangle a-\langle a,w\rangle b$, so that
$u\wedge v=t$. With $y,y'$ denoting the two inputs from $Y$, the
mixed bracket is
\[
[u\wedge y,y'\wedge v]=y\wedge y'+\langle y,y'\rangle t.
\]
On $\wedge^2Y$ this bracket maps onto $\fq$, and on $S^2Y$ it maps
onto $\Bbbk t$ by the symmetric form on $Y$. Hence $[Y_+,Y_-]=\fh$.

We now show that $\fg$ is simple, using the simplicity criterion for
contragredient Lie algebras of \cite{ACEOPS}. Let
$\rho\colon\fh\otimes Y_+\to Y_+$ and $\mathtt d\colon Y_+\otimes Y_-\to\fh$
be the restrictions of the bracket, and identify $Y_-$ with $Y_+^*$ through
$b_{Y\perp H}$. The resulting datum is reduced. Indeed, invariance and $[t,v]=v$ give
\[
 b_{Y\perp H}\bigl(t,\mathtt d(v,w)\bigr)=b_{Y\perp H}(v,w)
 \qquad(v\in Y_+,\ w\in Y_-).
\]
The right-hand side is a perfect pairing since $b_{Y\perp H}$ is non-degenerate and pairs only opposite weights. Thus $\mathtt d$ has zero left and right kernels, as required by \cite{APS}*{Definition~4.26}.

On $Y_+$, the factor $\fq$ acts by its inclusion in the skew-adjoint
endomorphisms of $Y$, and $t$ acts by the identity. Since the scalar
endomorphisms are self-adjoint, this action of $\fh$ is faithful, that is,
$\Ann Y_+=0$. In particular, $\fh$ has enough modules.

The decomposition \eqref{eq:orthogonal-three-grading} is a $\mathbb Z$-grading
with $Y_\pm$ in degrees $\pm1$, and $\fg$ is generated by $Y_-$, $\fh$ and $Y_+$.
Hence the inclusions induce a surjective graded morphism
$\widetilde\fg(\rho,\mathtt d)\to\fg$ whose kernel meets $\fh$ trivially. The
form $b_{Y\perp H}$ is symmetric, invariant and non-degenerate, and it has degree zero because $\ad(t)$-invariance allows only pairs of degrees whose sum is divisible by $p$, and here all sums lie between $-2$ and $2$. By
\cite{ACEOPS}*{Proposition 7.2}, we get $\fg\cong\fg(\rho,\mathtt d)$.

We check the hypotheses of \cite{ACEOPS}*{Theorem 7.12} for $\ttV=\tte_1=Y_+$. Namely, 
\begin{itemize}[leftmargin=*]
\item The datum is indecomposable, since its quiver has a single vertex with a loop.
\item Since $[Y_+,Y_-]=\fh$ and $[t,Y_\pm]=Y_\pm$, the derived algebra is
  $\fg'=\fg$. Hence $\fg'_0=\fh$.
\item $Y_+$ is a simple module over $\fg'_0=\fh$.
\end{itemize}
Therefore $\fg/(\Ann Y_+\cap\fh)=\fg$ is simple.

Finally, the three weight spaces show where the two Killing forms
differ. On restriction to $\fq$, the adjoint module $\fg$ consists
of the adjoint module $\fq$, the trivial line $\Bbbk t$, and two
copies of the natural module $Y$. Each copy of $Y$ contributes $b_Y$ to
the trace, so
\[
K_\fg|_\fq=K_\fq+2b_Y=(\dim Y)b_Y.
\]
On all of $\fg$, formula~\eqref{eq:orthogonal-forms} likewise gives
$K_\fg=(\dim Y)b_{Y\perp H}$, since $\dim H=2$. 
Thus whenever $\dim Y\neq0$, the Lie algebra $\fg=\fso(Y\perp H)$
is simple and strongly semisimple, and $\fq=\fso(Y)$ is the
invariantless summand of its split Cartan subalgebra
$\fh=\Bbbk t\oplus\fq$.

The simplicity of $\fq$ when $Y$ is invariantless and has at least two simple summands follows from the next result.

\begin{lemma}\label{lem:so-simple}
Let $Y=Y_1\perp\cdots\perp Y_r$ with $r\geq2$, where the $Y_i$ are pairwise nonisomorphic odd-indexed simple objects different from $\one$. Then $\fq=\fso(Y)$ is simple.
\end{lemma}

\begin{proof}
Write $\fq_{i}=\fso(Y_i)$ and $C_{ij}=Y_i\otimes Y_j$, $i<j$, for the blocks of \eqref{eq:orthogonal-blocks}.

The canonical action of $\ff=\fsl(L_2)$ on $Y_i$ preserves the form, so it
gives a Lie algebra map $\ff\to\fq_{i}$, which is injective because
$Y_i\neq\one,L_{p-1}$. Let $\ff_i\subseteq\fq_{i}$ be its image; then
$\fa=\ff_1\oplus\cdots\oplus\ff_r$ is linearly reductive \cite{EH}*{\S 4}.
Since $Y_i$ is odd-indexed, $\one$ occurs once in $Y_i\otimes Y_i^*$ and
$L_{p-1}$ does not occur, so the $\ff_i$-invariants of $\End(Y_i)$ are
$\one\,\id_{Y_i}$ as an internal subobject. Indeed, the induced $\ff_i$-action on $\End(Y_i)$ is the canonical one. Under $\End(C_{ij})\cong\End(Y_i)\otimes\End(Y_j)$ the two factors act separately. Exactness of tensor product gives
\[
 \End(C_{ij})^{\fa}
 =\End(Y_i)^{\ff_i}\otimes\End(Y_j)^{\ff_j}\cong\one .
\]
Taking $\Hom_{\Verp}(\one,-)$ gives $\operatorname{End}_\fa(C_{ij})=\Bbbk$, and $C_{ij}$ is a
simple $\fa$-module on which exactly $\ff_i$ and $\ff_j$ act non-trivially.
On the other hand, $\fq_{i}\simeq\wedge^2Y_i$ contains neither $\one$ nor
$L_{p-1}$, so on each of its simple constituents only $\ff_i$ acts
non-trivially. Thus different blocks have no common simple constituents, and
every ideal $I$ of $\fq$ is the sum of its intersections with the blocks.

Let $I\neq0$ be an ideal. If $I\cap\fq_{i}\neq0$, then
$[I\cap\fq_{i},C_{ij}]\neq0$ for every $j\neq i$, because $\fq_{i}$ acts
faithfully on $Y_i$; by simplicity of $C_{ij}$, $I\supseteq C_{ij}$. So in
any case $I$ contains a cross block $C_{ij}$.

We claim that then $I\supseteq\fq_{i}\oplus\fq_{j}$. By invariance of $b_Y$,
and since the blocks are pairwise orthogonal, the projection of
$[C_{ij},C_{ij}]$ onto $\fq_{i}\oplus\fq_{j}$ is the transpose of the action
map $\fq_{i}\oplus\fq_{j}\to\End(C_{ij})$,
$x_i+x_j\mapsto x_i\otimes1+1\otimes x_j$. This map is injective: the partial
trace over $Y_j$ sends $x_i\otimes1+1\otimes x_j$ to $(\dim Y_j)\,x_i$, since
skew-adjoint endomorphisms have trace zero, and $\dim Y_j\neq0$; similarly
for $x_j$. Hence $[C_{ij},C_{ij}]$ projects onto $\fq_{i}\oplus\fq_{j}$,
proving the claim.

By the previous paragraph applied to $\fq_{i}$ and $\fq_{j}$, $I$ contains
all cross blocks $C_{ik}$ and $C_{jk}$, and then, by the claim, all diagonal
blocks. Since $I$ contains every diagonal block, it also contains
every mixed block $C_{k\ell}=[\fq_k,C_{k\ell}]$.
Thus $I=\fq$, and $\fq$ is simple, being non-abelian.
\end{proof}

\subsection{Three invariantless simple factors}

We now apply the orthogonal construction to show that the
invariantless simple factors of a split Cartan subalgebra need
not be linearly reductive. In each example, the ambient Lie algebra
$\fg=\fso(Y\perp H)$ is simple with non-degenerate Killing form,
and its split Cartan subalgebra is
$\fh=\Bbbk t\oplus\fq$, where $\fq=\fso(Y)$ is also simple.
We will nevertheless exhibit a finite-length $\fq$-module that
is not semisimple.

The first example shows that this can happen even when $\fq$ has non-degenerate Killing form. Here $\dim\fq=0$, and this vanishing
is what makes the proof of failure of linear reductivity work. In the second, the Killing form of $\fq$ vanishes, although the
restriction of the ambient Killing form to $\fq$ is non-degenerate. In the third, $\fq$ has both non-zero categorical dimension and
non-degenerate Killing form, yet still fails to be linearly reductive.

\begin{example}
\label{ex:nonreductive}
Let $p\geq7$ and take $Y=L_3\perp L_{p-2}$ in \eqref{eq:orthogonal-ambient}. Since $\dim Y=1$ in $\Bbbk$, \eqref{eq:orthogonal-forms} gives $\dim\fq=0$ and $K_\fq=-b_Y$. Thus $\fq$ is strongly semisimple, and it is simple by Lemma \ref{lem:so-simple}. We show that $\fq$ is not linearly reductive.

The Killing form gives an epimorphism of $\fq$-modules $K_\fq\colon\fq\otimes\fq\to\one$. A section would be a $\fq$-module map $\one\to\fq\otimes\fq$. Since $\fq$ is simple, every invariant bilinear form on $\fq$ is a multiple of $K_\fq$ \cite{ACEOPS}*{Proposition~4.4}. Hence every such map is a multiple $\lambda c$ of the copairing $c$ inverse to $K_\fq$, and then
\[
\id_\one=\lambda\,K_\fq\circ c=\lambda\,(\dim\fq)\id_\one=0,
\]
a contradiction. So $\fq\otimes\fq$ is not semisimple.
\end{example}

\begin{example}\label{ex:zero-killing-factor}
Let $p\geq7$ and $Y=\one\perp L_3\perp L_{p-2}$. The factor $\fq$ in \eqref{eq:orthogonal-ambient} is again simple
and not linearly reductive, but now
\begin{align}\label{eq:zero-killing-factor-ex2}
\dim Y&=2, & \dim\fq&=1, & K_\fq&=0, & K_\fg&=2b_{Y\perp H}.
\end{align}
Hence this example shows that non-degeneracy of the ambient Killing form does not imply non-degeneracy of the factor's own Killing form.

Put $Y_0=L_3\perp L_{p-2}$ and $\fq_0=\fso(Y_0)$, the algebra of Example \ref{ex:nonreductive}. $\fq_0\subseteq\fq$ lies in $\Verp^+$, where linear reductivity passes to Lie subalgebras \cite{EH}*{Lemma 2.7}, $\fq$ is not linearly reductive. 
For simplicity, Lemma \ref{lem:so-simple} does not apply because of the summand $\one$. Instead, as a $\fq_0$-module,
\[
\fq=\fso(\one\perp Y_0)=\fq_0\oplus Y_0,
\]
where $Y_0=\one\otimes Y_0$ is the cross block. Both summands are simple by \Cref{ex:nonreductive} and the construction above, and they are nonisomorphic since their dimensions are $0$ and $1$. Hence every ideal is a sum of these summands. Neither summand is an ideal, since $[\fq_0,Y_0]=Y_0$ and $[Y_0,Y_0]=\wedge^2Y_0=\fq_0$. Thus $\fq$ is simple.
\end{example}

\begin{example}\label{ex:non-zero-dimension-factor}
Let $p\geq11$ and $Y=L_3\perp L_5\perp L_{p-2}$. The factor $\fq$ in \eqref{eq:orthogonal-ambient} is simple by Lemma \ref{lem:so-simple}, and $\fq$ is again not linearly reductive since it contains $\fso(L_3\perp L_{p-2})$, see \cite{EH}*{Lemma 2.7} and Example \ref{ex:nonreductive}. Also, 
\begin{align*}
\dim Y&=6, & \dim\fq&=15, & K_\fq&=4b_Y, & K_\fg&=6b_{Y\perp H}.
\end{align*}
Hence, $\dim\fq\neq0$ and $K_\fq$ is non-degenerate, so the vanishing dimension in Example \ref{ex:nonreductive} is not necessary for failure of linear reductivity. In this example and in Example~\ref{ex:zero-killing-factor}, an explicit nonsemisimple module is the left regular module $U(\fq)$. It is finite by PBW and finiteness of $S(\fq)$, since $\fq$ is invariantless. It is projective because $\Hom_{\fq}(U(\fq),-)=\Hom_{\Verp}(\one,-)$. If its augmentation onto $\one$ split, then $\one$ would be projective. Rigidity would make every finite $\fq$-module projective, contrary to the failure of linear reductivity just proved.
\end{example}

\begin{remark}
The first factor, $\fso(L_3\perp L_{p-2})$, appears for $p\geq11$ in \cite{N}*{\S 6, item (14)}, where the simple objects are indexed by highest weight. It arises from $\mathfrak{osp}(3|2)$ by restriction to the diagonal $\mathrm{SL}_2$ in its even subgroup, followed by the semisimplification of \cite{N}*{\S 3.1, 3.10}. The even natural module becomes $L_3$, while the odd natural module becomes $L_{p-1}\otimes L_2\simeq L_{p-2}$.

Adjoining a trivial even line or the $5$-dimensional simple $\mathrm{SL}_2$-module gives the second and third factors from $\mathfrak{osp}(4|2)$ and $\mathfrak{osp}(8|2)$, respectively. In each case, adjoining $H$ corresponds to adding two trivial even directions.
\end{remark}

\end{document}